\documentclass{amsart}
\usepackage{array}
\newcolumntype{P}[1]{>{\raggedright\let\newline\\\arraybackslash\hspace{0pt}}m{#1}}
\usepackage{graphicx,verbatim, amsmath, amssymb, amsthm, amsfonts, epsfig, amsxtra,ifthen,mathtools,%epstopdf,
caption,enumitem,hhline,bbm,capt-of,longtable}	
\usepackage{refcount}
\usepackage[bookmarks=true, bookmarksopen=false,%
    colorlinks=true,%
    linkcolor=darkblue,%
    citecolor=darkblue,%
    filecolor=darkblue,%
    menucolor=darkblue,%
    linktoc=all,%
    urlcolor=darkblue
]{hyperref}

\usepackage{xcolor}
\definecolor{darkblue}{cmyk}{1,0.3,0,0.1}  %blue

\newtheorem{proposition}{Proposition}[section]
\newtheorem{theorem}[proposition]{Theorem}
\newtheorem{corollary}[proposition]{Corollary}
\newtheorem{lemma}[proposition]{Lemma}
\newtheorem{conjecture}[proposition]{Conjecture}

\theoremstyle{definition}
\newtheorem{example}[proposition]{Example}

\theoremstyle{remark}
\newtheorem{remark}[proposition]{Remark}

\usepackage{color}

\newcommand{\margincolor}{red}      
\definecolor{darkgreen}{rgb}{0,0.7,0}

\newcounter{margincounter}
\newcommand{\marginnum}{
\ifnum\value{margincounter}<10
\textcolor{\margincolor}{\begin{picture}(0,0)\put(2.2,2.4){\circle{9}}\end{picture}\footnotesize\arabic{margincounter}}
\else\ifnum\value{margincounter}<100
\textcolor{\margincolor}{\begin{picture}(0,0)\put(4.256,2.5){\circle{11}}\end{picture}\footnotesize\arabic{margincounter}}
\else
\textcolor{\margincolor}{\begin{picture}(0,0)\put(6.8,2.5){\circle{14}}\end{picture}\footnotesize\arabic{margincounter}}
\fi\fi
}

\makeatletter
\newcommand{\switchmargin}{
\if@reversemargin
\normalmarginpar
\else
\reversemarginpar
\fi
}
\makeatother

\newcommand{\newword}[1]{\textbf{\emph{#1}}}

\newcommand{\meetCon}{\mathsf{Con}_\meet}

\newcommand{\JIconm}[2]{\mathsf{JIcon}_\meet(#1\covered#2)}

\newcommand{\MIconm}{\mathsf{MIcon}_\meet}

\newcommand{\JIrr}{\mathsf{JIrr}}
\newcommand{\MIrr}{\mathsf{MIrr}}
\newcommand{\edges}{\mathsf{edges}}
\newcommand{\nonedges}{\mathsf{nonedges}}
\newcommand{\covers}{\gtrdot}
\newcommand{\covered}{\lessdot}
\newcommand{\set}[1]{{\lbrace #1 \rbrace}}
\newcommand{\sett}[1]{{\bigl\lbrace #1 \bigr\rbrace}}

\newcommand{\pidown}{\pi_\downarrow}
\newcommand{\pides}[1]{\pi^\des_{\downarrow(#1)}}
\newcommand{\pdt}{\pidown^\Theta}

\newcommand{\br}[1]{{\langle #1 \rangle}}

\newcommand{\D}{{\mathbf D}}
\newcommand{\E}{{\mathcal E}}

\newcommand{\join}{\vee}
\newcommand{\meet}{\wedge}
\renewcommand{\Join}{\bigvee}
\newcommand{\Meet}{\bigwedge}

\renewcommand{\th}{^\text{th}}

\newcommand{\0}{{\hat{0}}}

\newcommand{\Bp}{\mathbf{B}^+}
\newcommand{\Bpred}{\mathbf{B}^+_{\mathrm{red}}}
\newcommand{\into}{\hookrightarrow}
\newcommand{\w}{\boldsymbol{w}}
\newcommand{\g}{\boldsymbol{g}}
\newcommand{\x}{\boldsymbol{x}}
\newcommand{\y}{\boldsymbol{y}}
\newcommand{\e}{\boldsymbol{e}}
\newcommand{\s}{\boldsymbol{s}}
\renewcommand{\t}{\boldsymbol{t}}
\renewcommand{\u}{\boldsymbol{u}}
\newcommand{\Weak}{\mathsf{Weak}}
\newcommand{\Wm}{\Weak^{(m)}}
\newcommand{\Wk}{\Weak^{(k)}}
\newcommand{\Winf}{\Weak^{(\infty)}}
\newcommand{\des}{\mathrm{des}}

\newcommand{\Proj}{\mathrm{Proj}}
\newcommand{\Camb}{\mathsf{Camb}}
\newcommand{\Cambm}{\Camb^{(m)}}

\newcommand{\m}{\mathsf{m}}
\newcommand{\inv}{\mathrm{inv}}

\newcommand{\Thcm}{\Theta_c^{(m)}}
\newcommand{\Thcinvm}{\Theta_{c^{-1}}^{(m)}}
\newcommand{\Thdesm}{\Theta_\des^{(m)}}

\allowdisplaybreaks

\title{$m$ is for meet-congruence}
\author{Nathan Reading}
\author{Tanvi Thummar}
\thanks{Partially supported by the National Science Foundation under Grant Number DMS-2054489 and by the Simons Foundation under grant number SFI-MPS-TSM-00013393.}

\begin{document}

\begin{abstract}
Lattice congruences and quotients of the weak order on a finite Coxeter group are a rich source of combinatorial insight. 
Recently, Stump, Thomas, and Williams defined the $m$-eralized weak order associated to a finite Coxeter group, as a way of constructing $m$-eralized Cambrian lattices.
The case $m=1$ recovers the usual weak order and Cambrian lattices.
Lattice congruences and quotients are less useful in the case $m>1$, in a sense that we make precise.
We show, by several explicit constructions, that meet-congruences and meet-quotients play a crucial role in the combinatorics of the $m$-weak order.
Most notably, we show that each $m$-eralized Cambrian lattice is a meet-quotient of the $m$-eralized weak order.
Meet-congruence considerations also lead to a map on the $m$-eralized weak order that behaves analogously to the left descent map on a Coxeter group.
Some of our results also apply to the $m$-eralized weak order on an infinite Coxeter group.
\end{abstract}
\maketitle

\vspace{-15pt}

\setcounter{tocdepth}{2}
\tableofcontents

\vspace{-15pt}

\section{Introduction}\label{intro sec}
This paper is about the $m$-eralized weak order or $m$\nobreakdash-weak order $\Wm(W)$ associated to a Coxeter group~$W$, for $0\le m\le\infty$, which coincides in the case $m=1$ with the usual weak order on~$W$.
The $m$-eralized weak order was defined by Stump, Thomas, and Williams~\cite{Cataland}, building on enumerative work of Dehornoy~\cite{Dehornoy}.
They worked under the assumption that~$W$ is finite, but there is an $m$-weak order associated to arbitrary Coxeter group~$W$, which is always a meet-semilattice and is a lattice if and only if $W$ is finite.

The motivations for the Stump--Thomas--Williams work lie in Coxeter-Catalan combinatorics, or more correctly Coxeter-Fuss-Catalan combinatorics:
The ``$m$'' in ``$m$-eralized weak order'' is the same Fuss-Catalan parameter that appears in $m$\nobreakdash-divisible noncrossing partitions~\cite{Armstrong}, in the $m$-cluster complex~\cite{gcccc}, and in the $m$\nobreakdash-Shi or $m$-Catalan arrangements~\cite{Ath,Haiman}.
The $m$-eralized weak order was introduced in~\cite{Cataland} in order to define and study the $m$-eralized Cambrian (or $m$-Cambrian) lattices.
These are sublattices of the $m$-weak order that generalize the Cambrian lattices~\mbox{\cite{cambrian,sort_camb}}.
An $m$-Cambrian lattice depends on the choice of a Coxeter element $c$, and the elements of the $m$-Cambrian lattice are the $c$-sortable elements, as generalized to the Fuss-Catalan setting by Stump, Thomas, and Williams~\mbox{\cite[Chapter~6]{Cataland}}.

A lot of interesting combinatorics of the usual ($m=1$) weak order on a finite Coxeter group~$W$ is connected to lattice congruences of the weak order and their associated quotients.  
For basic facts about lattice congruences, from a combinatorial point of view, see \cite[Section~9-5]{regions9}.
For lattice congruences of the weak order order specifically, see \cite{congruence,regions9,regions10}.
Examples include lattice congruences whose quotients are standard parabolic subgroups and a lattice congruence whose classes are the fibers of the descent map.
A much richer family of examples is the Cambrian lattice congruences and their quotients, the Cambrian lattices, which are counted by the $W$-Catalan numbers. 

As Stump, Thomas, and Williams observe in \cite[Section~6.6]{Cataland}, the $m$-eralized Cambrian lattice is \emph{not} a lattice quotient of the weak order, and generally speaking, lattice congruences of the $m$-weak order do not appear to play an important role.
The main thesis of this paper is that \emph{meet-congruences} of the $m$-weak order (as opposed to \emph{lattice congruences}) play a crucial combinatorial role.

As much as possible, we work in the general setting, with no requirement that~$W$ be finite.
The most important place where we restrict our attention to finite $W$ is in the results on $m$-Cambrian meet-congruences and $m$-Cambrian lattices.
It seems likely that many or all of our results on $m$-Cambrian lattices generalize to analogous results on $m$-Cambrian meet-semilattices when $W$ is infinite.
However, our proofs use some technology of sortable elements in $\Wm(W)$, developed in~\cite{Cataland}, that is currently only available for finite $W$.

We now briefly summarize our results. 
Examples of many of these results are found throughout the paper.
Generalizing the definition from \cite{Cataland} to allow infinite~$W$, we define the $m$-weak order for $0\le m\le\infty$.
Restricting to finite $W$, we make precise the statement made above that lattice congruences do not play an important role in the combinatorics of the $m$-weak order by showing that, under mild conditions on $W$, there are no nontrivial lattice congruences on $\Winf(W)$ \mbox{(Theorem~\ref{no lattice cong})}, and giving analogous statements (Proposition~\ref{few lattice congs} and Corollary~\ref{very few lattice congs}) that greatly restrict the possibilities for lattice congruences when $1<m<\infty$. 

As a contrast to this negative result about lattice congruences, we prove positive results about meet-congruences of the $m$-weak order, including $m$-analogs of the results on lattice congruences/quotients of the weak order that are mentioned above.
For $m<\infty$, we construct a meet-congruence on $\Winf(W)$ whose associated meet-quotient is the $m$-weak order $\Wm(W)$.  (See Theorem~\ref{mWeak hom}.)
Restricting this meet congruence to $\Wk$ for any $k\ge m$, we realize $\Wm(W)$ as a meet-quotient of $\Wk(W)$.
We also realize $\Wm(W)$ as a meet-quotient of $\Wk(W)$ in a different way (Proposition~\ref{nabla m}).
We show, for $0\le m\le\infty$ and any standard parabolic subgroup~$W_J$ of~$W$, that the map from $\Wm(W)$ to $\Wm(W_J)$ is a surjective meet-homomorphism (Theorem~\ref{para Bp}).

The most significant results of the paper concern the $m$-Cambrian lattices.
We show (Proposition~\ref{pidown max}) that when $W$ is finite, there is a well-defined map $\pidown^c$ sending each element~$x$ of the $m$-weak order to the maximum $c$-sortable element below~$x$.
We show that the fibers of $\pidown^c$ constitute a meet-congruence that we call the $m$\nobreakdash-Cambrian meet-congruence (Theorem~\ref{mCamb mc}).
In particular, we recover the fact that the $m$-Cambrian lattice is a join-sublattice of the $m$-weak order when $W$ is finite, and prove the analogous statement when $W$ is infinite.
The finite-type fact is half of \cite[Theorem~6.2.6]{Cataland}.
We do not give a separate proof of the other half, which says that the $m$-Cambrian lattice is also a meet-sublattice of the $m$-weak order.

We also give a precise and surprisingly simple description of the join-irreducible elements of the $m$-Cambrian lattice (Theorem~\ref{sort ji char}) and we conjecture a related description of all cover relations in the $m$-Cambrian lattice (Conjecture~\ref{mCamb covers}).

We characterize the meet-congruence obtained as the join (in the lattice of meet-congruences) of the $m$-Cambrian meet-congruences associated to a Coxeter element and its inverse (Theorem~\ref{pidown des}).
Since the analogous lattice congruence in the $m=1$ case consists of the fibers of the (left) descent map, we are led to define an $m$-eralization of the descent map.
This $m$-descent map is a meet-homomorphism whose quotient (when $W$ is finite) is a product of chains of length~$m$.
The bottom elements of the associated meet-congruence have a simple description in terms of the longest elements of finite parabolic subgroups.
See Theorem~\ref{des}.

We characterize some of the meet-congruences mentioned above as the smallest meet-congruence setting certain pairs of elements congruent (specifically parabolic meet-congruences in Theorem~\ref{para m finite}.\ref{para m ji} and meet-congruences decreasing $k$ to $m$ in Proposition~\ref{del m}).
We characterize some more precisely as joins of completely join-irreducible meet-congruences (Proposition~\ref{del m}.\ref{del m join}).
We characterize others as meets of completely meet-irreducible meet-congruences (specifically $m$-Cambrian meet-congruences in Theorem~\ref{mCamb char}.\ref{mCamb meet of mi} and descent meet-congruences in Theorem~\ref{des}.\ref{des meet of mi}).
When we give the latter type of characterization, there are several good ways to rephrase the characterization.
For example, the $m$-Cambrian meet-congruence is the largest meet-congruence not contracting any edges of the form $j_*\covered j$ such that $j$ is a $c$-sortable join-irreducible element and $j_*$ is the unique element it covers (Theorem~\ref{mCamb char}.\ref{mCamb largest}).
(The case $m=1$, with $W$ allowed to be infinite, is \cite[Theorem~4.1.2]{meetcong}.)  
Furthermore, the $m$-weak order has a property called lower-polygonality, and therefore we can characterize $\Thcm$ locally as well:  
The set of edges of $\Wm(W)$ that are not contracted by $\Thcm$ is the smallest set that contains the edges $j_*\covered j$ for~$j$ $c$-sortable and join-irreducible and that is closed under a local operation called meet-contraforcing in polygons.
We characterize $\Thdesm$ similarly in Theorem~\ref{des}.\ref{des largest}\nobreakdash--\ref{des contra}.

\subsubsection*{Acknowledgements}
The authors are grateful for helpful conversations with Vic Reiner, Christian Stump, and Nathan Williams.
An extended abstract of this paper was presented at FPSAC 2026 and appears as~\cite{mformeetFPSAC}.
We thank the anonymous referees for helpful comments on the extended abstract.

\subsubsection*{Non-AI Statement}
This paper, including research, writing, and figures, was created without the use of artificial intelligence.
 
\section{Meet-congruences}\label{meetcomb sec}  
In this section, we review  basic definitions and combinatorial facts about meet-congruences of finitary meet-semilattices, following the exposition in \cite[Section~2]{meetcong}.  
All numbered results in this section are proved in \cite[Section~2]{meetcong}.
(If we are aware of other attributions for the results, we point them out explicitly here.  
More details about such attributions are in~\cite[Section~2]{meetcong}.)
We assume the most basic definitions about partially ordered sets, meet-semilattices, and lattices.

We write $x\meet y$ for the meet in a meet-semilattice $L$ and $\Meet U$ for the meet of a finite, nonempty subset of $L$.
Dually, we write $x\join y$ and $\Join U$ for the join, when these exist.
We will consider \newword{finitary} meet-semilattices, meaning that for every $x\in L$, the set $\set{y\in L:y\le x}$ is finite.
A finitary meet-semilattice has a unique minimal element~$\0$.
In a finitary meet-semilattice, the join of a pair or of a set exists if and only if some upper bound exists.

When $\Theta$ is an equivalence relation on $L$, we will write $x\equiv_\Theta y$ when $x$ and $y$ are equivalent modulo $\Theta$.
The equivalence relation $\Theta$ is a \newword{meet-congruence} if whenever $x_1\equiv_\Theta x_2$ and $y_1\equiv_\Theta y_2$, then also $x_1\meet y_1\equiv_\Theta x_2\meet y_2$.
If $L$ is also a lattice, $\Theta$ is a \newword{lattice congruence} if it also satisfies the analogous condition on joins.
A subset $U\subseteq L$ is a \newword{meet-sublattice} of $L$ if it is closed under the meet operation.
A \newword{meet-homomorphism} is a map $\eta$ between meet-semilattices satisfying $\eta(x\meet y)=\eta(x)\meet\eta(y)$.
In this case, the set of nonempty fibers of $\eta$ is a meet-congruence.

A subset $U\subseteq L$ is \newword{order-convex} if whenever $x,y\in U$ have $x\le y$, the entire interval $[x,y]$ is in~$U$.
We quote an order-theoretic characterization of meet-congruences that was pointed out in \cite[Proposition~3.3]{BarnardMcConville}, \cite[Proposition~37]{PilaudPoliakova}.

\begin{proposition}\label{meet cong order}
An equivalence relation $\Theta$ on a finitary meet-semilattice $L$ is a meet-congruence if and only if 
\begin{enumerate}[label=\rm(\roman*), ref=(\roman*)]
\item\label{meet cong order 1}
Each $\Theta$-class is order-convex in $L$ and has a unique minimal element, and 
\item\label{meet cong order 2}
The map $\pdt$ mapping each element to the minimal element of its $\Theta$-class is order-preserving.
\end{enumerate}
\end{proposition}

If $\Theta$ is a meet-congruence of $L$, the \newword{quotient} $L/\Theta$ is the set of $\Theta$-classes, having $C_1\le C_2$ if and only if there exist $x_1\in C_1$ and $x_2\in C_2$ with $x_1\le x_2$ in $L$.
The meet of the class of $x$ and the class of $y$ is defined to be the class of $x\meet y$.
Write $\pdt(L)$ for the subposet of $L$ induced by the image of $\pdt$ (the set of bottom elements of $\Theta$-classes).
Part of the following proposition appears in \cite[Proposition~3.3]{BarnardMcConville}.
Some care must be taken with the proposition, because $\pdt(L)$ might not be a meet-sublattice of $L$. 
See \cite[Remark~2.1.6]{meetcong}.
Because of Proposition~\ref{quot pidown}, we sometimes refer to $\pdt(L)$ as the quotient.

\begin{proposition}\label{quot pidown}
Suppose $L$ is a finitary meet-semilattice and $\Theta$ is a meet-con\-gru\-ence on $L$.
The subposet $\pdt(L)$ is a meet-semilattice, isomorphic to the quotient~$L/\Theta$.
The map $\pdt$ is a surjective meet-homomorphism from $L$ to $\pdt(L)$.
\end{proposition}

A subset $U$ of $L$ is a \newword{partial join-sublattice} if whenever $x,y\in U$ and $x\join y$ exists in $L$, then also $x\join y\in U$.
The following result is due to Freese and Nation~\cite{FreeseNation}.

\begin{proposition}\label{quot partial}
Suppose $L$ is a finitary meet-semilattice and $U\subseteq L$.
\begin{enumerate}[label=\bf\alph*., ref=\alph*]
\item \label{qp1}
The following are equivalent. 
\begin{enumerate}[label=\rm(\roman*), ref=(\roman*)]
\item \label{is pdtL}
There exists a meet-congruence $\Theta$ such that $U=\pdt(L)$.
\item \label{is partial}
$U$ is a partial join-sublattice of $L$ and contains~$\0$.
\item \label{partial char}
For all $x\in L$, the set $\set{a\in U:a\le x}$ has a unique maximal element.
\end{enumerate}
\item \label{qp2}
If $\Theta$ is a meet-congruence with $U=\pdt(L)$, the map $\pdt$ sends an element $x\in L$ to the largest element of $U$ below~$x$.
\end{enumerate}
\end{proposition}

\begin{proposition}\label{quot is lat}
Suppose $L$ is a finitary lattice and $\Theta$ is a meet-congruence of~$L$.
Then $\pdt(L)$ is a lattice.
\end{proposition}

\begin{proposition}\label{quot covers}
Suppose $L$ is a finitary meet-semilattice and $\Theta$ is a meet-con\-gru\-ence on $L$.
For each $x$ in the quotient $\pdt(L)$, the set of elements covered by~$x$ in $\pdt(L)$ is the set of maximal elements of the set $\{\pdt(a):a\covered_L x\}$.
\end{proposition}

An element $j\in L$ is \newword{join-irreducible} if any subset $U$ with $\Join U=j$ has $j\in U$.
A \newword{meet-irreducible} element is defined dually.
Since $L$ is finitary, $j$ is join-irreducible if and only if it covers exactly one element.
We write $j_*$ for this element.
We write $\JIrr(L)$ for the set of join-irreducible elements of $L$, and similarly $\MIrr(L)$.

Meet-congruences are in particular set partitions of~$L$.
The \newword{partition lattice} of $L$ is the collection of set partitions of $L$, partially ordered by refinement order, with finer partitions lower in the order.
This is a \newword{complete lattice}, meaning that arbitrary sets (as opposed to only finite sets) admit meets and joins.
The meet is intersection of equivalence relations and the join is transitive closure of union of equivalence relations.
The set of all meet-congruences of $L$ is the \newword{meet-congruence lattice} $\meetCon(L)$.

\begin{proposition}\label{meetCon sub}
Suppose $L$ is a meet-semilattice.
Then $\meetCon(L)$ is a complete lattice, and in fact a complete sublattice of the partition lattice of~$L$.
\end{proposition}

It will be useful to know how the subsets $\pidown(L)$ behave under joins of meet-congruences.  
\begin{proposition}\label{join pidown}  
Suppose $L$ is a finitary meet-semilattice and suppose $U$ is a set of meet-congruences of $L$.
Then $\pidown^{\Join U}(L)=\bigcap_{\Theta\in U}\pdt(L)$.
\end{proposition}

An element $j$ of a complete lattice is \newword{completely join-irreducible} if and only if~$j$ is not the join of the set of elements strictly below $j$.  
In this case, $j$ covers a unique element $j_*$, which is the join of the elements strictly below $j$.  
(However, an element $x$ might fail to be completely join-irreducible and still have the property that there is exactly one element $x_*$ covered by $x$, as there might be elements below~$x$ that are not below $x_*$.)
A \newword{completely meet-irreducible} element is defined dually.

We refer to cover relations in $L$ as \newword{edges} of $L$.
A meet-congruence $\Theta$ \newword{contracts} an edge $a\covered b$ if $a\equiv_\Theta b$.
Because $\meetCon(L)$ is a complete sublattice of the partition lattice (and more specifically because it is a complete meet-sublattice of the partition lattice), for any edge $a\covered b$, there is a unique smallest meet-congruence $\JIconm ab$ contracting that edge.

Given $\Theta\in\meetCon(L)$, write $\edges(\Theta)$ for the set of edges contracted by~$\Theta$.
The following theorem implies that a meet-congruence $\Theta$ is determined by $\edges(\Theta)$, furthermore shows that the meet-congruence $\JIconm ab$ associated to each edge $a\covered b$ is completely join-irreducible, and also shows that all completely join-irreducible meet-congruences are of the form $\JIconm ab$.

\begin{theorem} \label{ji mc thm}
Suppose $L$ is a finitary meet-semilattice.
\begin{enumerate}[label=\bf\alph*., ref=\alph*]
\item\label{con bij}
The map sending an edge $a\covered b$ to 
$\JIconm ab$ is a bijection from the set of edges of $L$ to the set of completely join-irreducible meet-congruences of~$L$.
\item\label{join_smallest_meet_cong}
If $\Theta \in \meetCon(L)$, then $\displaystyle\Theta = \Join_{a \covered b, \ a \equiv_\Theta b} \JIconm ab$.
\item\label{max below}
The unique maximal meet-congruence strictly below $\JIconm ab$ in $\meetCon(L)$ contracts every edge contracted by $\JIconm ab$ except $a\covered b$.
\end{enumerate}
\end{theorem}

The following theorem can be taken as the definition of $\MIconm(x)$, for any $x\in L\setminus\set\0$, and shows that the completely meet-irreducible meet-congruences are precisely the meet-congruences $\MIconm(x)$.
The definition of $\MIconm(x)$ can be rephrased as follows:  $\MIconm(x)$ is the coarsest (largest) meet-congruence $\Theta$ with $x\in\pdt$.
Part of this theorem is due to Freese and Nation~\cite[Theorem~1]{FreeseNation}.

\begin{theorem}\label{mi mc thm}
Suppose $L$ is a finitary meet-semilattice.
\begin{enumerate}[label=\bf\alph*., ref=\alph*]
\item\label{uncon}  
If $x\in L\setminus\set{\0}$, the set $\sett{\Theta\in\meetCon(L):x=\pdt(x)}$ has a unique maximal element $\MIconm(x)$.
\item\label{2 classes}
Each meet-congruence $\MIconm(x)$ has exactly two classes, $\set{z\in L:z\ge x}$ and $\set{z\in L:z\not\ge x}$.
\item\label{mi mc bij}
The map sending $x$ to $\MIconm(x)$ is a bijection from $L\setminus\set{\0}$ to the set of completely meet-irreducible meet-congruences of~$L$.
\item\label{mi coatom}
A meet-congruence is completely meet-irreducible in~$\meetCon(L)$ if and only if it is a coatom of~$\meetCon(L)$.
\item\label{meet of mi}
If $\Theta\in\meetCon(L)$, then 
$\displaystyle\Theta=\Meet_{x\in\pdt(L)\setminus\set{\0}}\MIconm(x)$.
\item\label{better meet of mi}
If $\Theta\in\meetCon(L)$, then 
$\displaystyle\Theta=\Meet_{x\in\JIrr(\pdt(L))}\MIconm(x)$.
\item\label{minimal meet of mi}
If $\Theta\in\meetCon(L)$, then $\sett{\MIconm(x):x\in\JIrr(\pdt(L))}$ is the unique minimal set of completely meet-irreducible meet-congruences whose meet is~$\Theta$.  
\item\label{max not contracting edges}  
If $\Theta\in\meetCon(L)$, then $\Theta$ is the unique largest meet-congruence in $\meetCon(L)$ that does not contract any edges $(a\covered b)$ such that $b\in\JIrr(\pdt(L))$.
\end{enumerate}
\end{theorem}

In general, the set $\JIrr(\pdt(L))$ (the set of elements of $\pdt(L)$ that are join-irreducible as elements of $\pdt(L)$) might be larger than $\JIrr(L)\cap\pdt(L)$ (the set of elements of $\pdt(L)$ that are join-irreducible as elements of $L$).
The following theorem characterizes the case where these two sets actually coincide.

\begin{theorem}\label{ji sets coincide}
Suppose $L$ is a finitary meet-semilattice and $\Theta$ is a meet-con\-gru\-ence on $L$.
The following are equivalent.
\begin{enumerate}[label=\rm(\roman*), ref=(\roman*)]
\item\label{2 ji}
$\JIrr(\pdt(L))=\JIrr(L)\cap\pdt(L)$.
\item\label{covers separate}
If $x\in\pdt(L)\setminus\set{\0}$ and $x$ covers more than one element in $L$, then the set ${\sett{\pdt(a):a\covered_Lx}}$ has least two distinct maximal elements.
\item\label{JIrrL meet of mi}
The set $\sett{\MIconm(x):x\in\JIrr(L)\cap\pdt(L)}$ is the unique minimal set of completely meet-irreducible meet-congruences whose meet is $\Theta$.  
\end{enumerate}
\end{theorem}

An interval in $L$ is called a~\newword{polygon} if it is the union of two finite maximal chains from $x$ to $y$, each chain having three or more elements, with the chains disjoint except at $x$ and $y$.
We say $L$ is \newword{lower-polygonal} if, for every pair $x_1,x_2$ of elements, both covered by some element $y$, the interval $[x_1\meet x_2,y]$ is a polygon.
The edges in a polygon $[x,y]$ are \newword{top edges} (incident to $y$) or \newword{bottom edges} (incident to $x$), or \newword{side edges} (incident to neither $x$ nor $y$).
Two edges in the polygon are \newword{opposite} if they are not in the same chain.

If $L$ is lower-polygonal, a set $\E$ of edges of $L$ is closed under \newword{meet-forcing in polygons} if for every $a\covered b$ in $\E$ and every polygon $P$ such that $a\covered b$ is a top edge of $P$, the side edges and bottom edges of $P$ that are opposite to $a\covered b$ are also in~$\E$.
We say that $\E$ is \newword{transitively closed in polygons} if for every polygon $P$ with $k$ edges, if any $k-1$ of those edges are in~$\E$, then all edges of $P$ are in~$\E$.

Recall that given a meet-congruence $\Theta$, the notation $\edges(\Theta)$ means the set of edges contracted by~$\Theta$.

\begin{theorem}\label{mc and lp forcing}
Suppose $L$ is a finitary lower-polygonal meet-semilattice and~$\E$ is a set of edges of $L$.
There exists a meet-congruence $\Theta$ with $\edges(\Theta)=\E$ if and only if $\E$ is closed under meet-forcing in polygons and transitively closed in polygons.
\end{theorem}

A set $\E$ of edges of $L$ is closed under \newword{meet-contraforcing in polygons} if for every edge $a\covered b$ in $\E$ and every polygon $P$ such that $a\covered b$ is a bottom or side edge of $P$, the opposite top edge of $P$ is also in $\E$.

Given a meet-congruence $\Theta$, define $\nonedges(\Theta)$ to be the complement of $\edges(\Theta)$ (the set of edges of $L$ \emph{not} contracted by~$\Theta$).

\begin{theorem}\label{contra}
Suppose $L$ is a finitary lower-polygonal meet-semilattice and $\Theta$~is a meet-con\-gru\-ence on $L$.
Then $\nonedges(\Theta)$ is the smallest set of edges that is closed under meet-contraforcing in polygons and contains all edges $a\covered b$ such that $b\in\JIrr(\pdt(L))$.
\end{theorem}

We say $L$ is \newword{partial upper-polygonal} for every pair $y_1,y_2$ of elements, both covering some element~$y$, if $y_1\join y_2$ exists, then the interval $[x,y_1\join y_2]$ is a polygon.
We say that $L$ is \newword{upper-polygonal} for every pair $y_1,y_2$ of elements, both covering some element~$y$, the join $y_1\join y_2$ exists and the interval $[x,y_1\join y_2]$ is a polygon.
(One can show that a finitary upper-polygonal meet-semilattice is in fact a lattice.)
A finitary lattice $L$ is \newword{polygonal} if it is both upper-polygonal and lower-polygonal.

A \newword{downset} or \newword{order ideal} in $L$ is a subset~$X$ such that if $a\in X$ and $b\le a$, then $b\in X$.

\begin{lemma}\label{partial u-p partial join}
Suppose $L$ be a finitary, partial upper-polygonal meet-semilattice and $X$ is a downset in $L$.
Suppose that, whenever $x,y_1,y_2\in X$ have $x\covered y_1$ and $x\covered y_2$ and $y_1\join y_2$ exists, then $y_1\join y_2\in X$.
Then $X$ is a partial join-sublattice of~$L$.
\end{lemma}

\section{The $\infty$-weak order}\label{infweak sec}
In our treatment of the $m$-weak order, we have followed and generalized~\cite{Cataland}, with a lot of input from~\cite{Michel}, a paper by Michel containing results that Michel attributes variously to Charney~\cite{Charney1,Charney2}, Deligne~\cite{Deligne}, and Thurston~\cite{Thurston}.
In this section, we begin with the case $m=\infty$.
Some basic familiarity with Coxeter groups and the weak order will be helpful.
(A standard source is \cite{BjBr}, and some sources that are closely related to the material in this paper include \cite{congruence,cambrian,regions10,typefree}.)

Suppose $(W,S)$ is a Coxeter system and for each ${s,t\in S}$, let $\m(s,t)$ be the order of $st$ in $W$. 
(Unfortunately, $m$ is the standard symbol both for the order of $st$ and for $m$-weak order, and we are trying to ward off confusion by using different fonts.)
Given an integer $k\ge2$, let $(st)^{\frac k2}$ stand for the word that alternates $sts\cdots$ and has~$k$ letters.

The \newword{Artin monoid} $\Bp$ associated to $W$ is the \emph{monoid} generated by $S$ subject to the braid relations $(st)^{\frac{\m(s,t)}2}=(ts)^{\frac{\m(s,t)}2}$ for all $s\neq t\in S$ with $\m(s,t)<\infty$.
Thus the relations $s^2=1$ that are part of the definition of $W$ are omitted.
As usual, when $\m(s,t)=\infty$, no relation involving $s$ and $t$ is imposed.
The monoid $\Bp$ is (right and left) cancellative \cite[Proposition~2.4]{Michel}.
We say that $\Bp$ is of \newword{finite type} when $W$ is a finite Coxeter group.
When $W$ is finite, $\Bp$ it can be identified with the submonoid, generated by $S$, of the associated Artin group (the group generated by $S$ subject to the braid relations) by \cite[Corollary~3.2]{Michel}.

Each element $w\in\Bp$ has a well-defined \newword{length} $\ell(w)$, which is the length of any word for $w$ in the generators $S$.
The \newword{$\infty$-weak order} $\Winf(W)$ is the prefix order on $\Bp$:  the partial order with ground set $\Bp$ and with $u\le w$ if and only if there exists a word for $w$ with a prefix that is a word for~$u$.
Equivalently, every word for $u$ is a prefix of some word for $w$.

\begin{figure}
\scalebox{0.408}{
\includegraphics{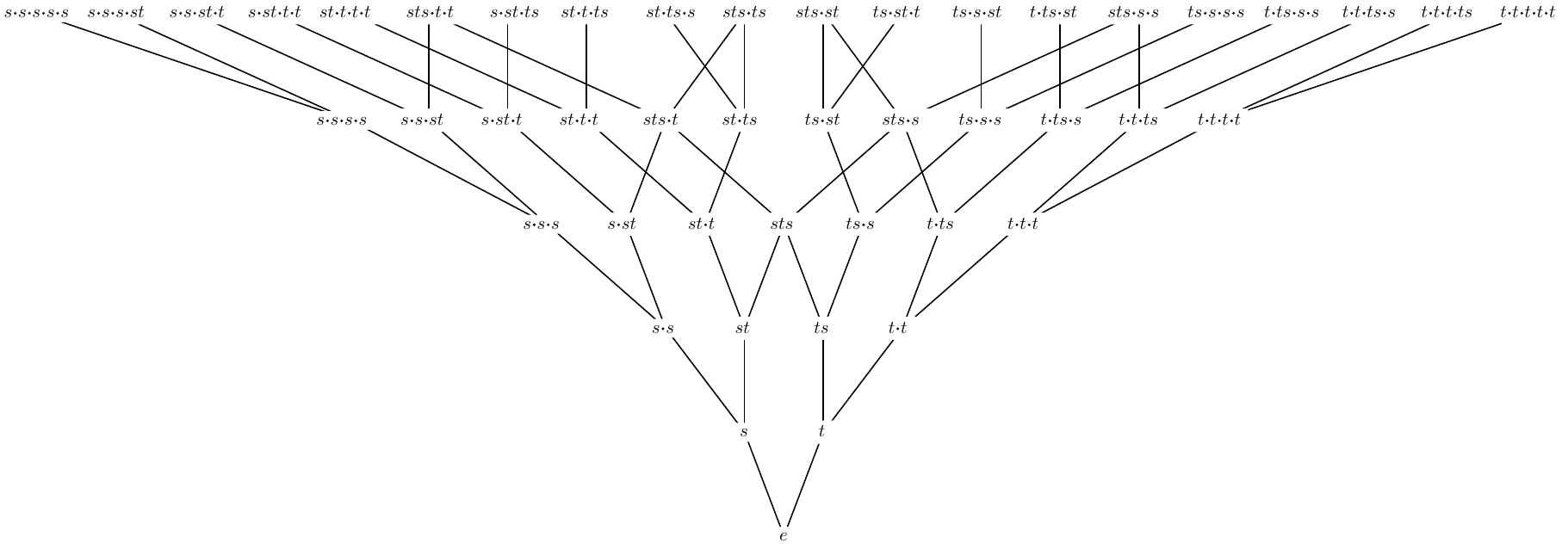}
}
\caption{Part of $\Winf(W)$ for $W$ of type $A_2$}
\label{inf weak fig}
\end{figure}

\begin{example}\label{inf weak}
Figure~\ref{inf weak fig} shows ranks $0$ through $5$ of $\Winf(W)$ for $W$ of type $A_2$.
The dots between letters may be ignored for now.
(They are explained in Example~\ref{inf weak gar}.)
In this figure and other pictures of $\Winf(W)$, as a design decision, we have used an extremely small font.
Presuming that most readers have an electronic copy, we prefer to make the labels small enough to fit the figure on the page while still allowing labels to be read by zooming in on the figure.
\end{example}

A finitary lattice $L$ is \newword{upper-homogeneous}, or \newword{upho} for short, if for every $x\in L$, the subposet induced by $\set{y\in L:x\le y}$ is isomorphic to $L$.  
See \cite{Hopkins1,Hopkins2} for background on upho lattices and references about upho posets more generally.

Most of the following theorem is a quotation of results from \cite{Michel}, and we will prove the remainder of the theorem using results of \cite{Michel} and a result of~\cite{GGSS}.

\begin{theorem}\label{Bp meet}  
The $\infty$-weak order $\Winf(W)$ is a finitary, lower-polygonal, partial upper-polygonal, upho meet-semilattice and is polygonal if $\m(s,t)<\infty$ for all $s,t\in S$.
If $W$ is finite, then $\Winf(W)$ is a finitary polygonal upho lattice.
\end{theorem}

The following lemma is useful in the proof of Theorem~\ref{Bp meet} and beyond.
The lemma is \cite[Proposition~2.5]{Michel}. 
(Closely related is a result of Brieskorn and Saito~\cite{BrieSa}, quoted as \cite[Lemma~2.2.1(2)]{Cataland}.)

\begin{lemma}\label{Bp poly lem}
Suppose $x\in\Bp$ and $s\neq t\in S$ have $s\le x$ and $t\le x$.
Then $\m(s,t)<\infty$ and $(st)^{\frac{\m(s,t)}2}\le x$.
\end{lemma}

\begin{proof}[Proof of Theorem~\ref{Bp meet}]
The meet-semilattice property is \cite[Proposition~2.6]{Michel} and the fact that $\Winf(W)$ is a lattice when $W$ is finite is found in \cite[Section~3]{Michel}.
A crude upper bound on the number of elements of $[\e,x]$ is the number of words of length $\le\ell(x)$ in the alphabet~$S$.
Thus $\Winf(W)$ is finitary.
The monoid~$\Bp$ is left- and right-cancellative by \cite[Proposition~2.4]{Michel}.
By \cite[Lemma~5.1]{GGSS}, the left-cancellative property implies that $\Winf(W)$ is upho.
If $x_1\covered y$ and $x_2\covered y$ for $x_1\neq x_2$, choose $s,t\in S$ such that $x_1s=y$ and $x_2t=y$.
The left-right dual of Lemma~\ref{Bp poly lem} implies that $(x_1\meet x_2)(st)^{\frac{\m(s,t)}2}=y$, so that $[x_1\meet x_2,y]$ is a polygon.
We see that $\Winf(W)$ is lower-polygonal.
Suppose $x$ is covered by distinct elements $y_1$ and $y_2$ and an upper bound for $y_1$ and $y_2$ exists.
Then $y_1=xs$ and $y_2=xt$ for some $s\neq t\in S$ and $y_1\join y_2=xz$ for some $z$.
Since $\Bp$ is cancellative, $s\join t=z$.
Lemma~\ref{Bp poly lem} says that $(st)^{\frac{\m(s,t)}2}\le z$.
Therefore also $(st)^{\frac{\m(s,t)}2}=z$, so $y_1\join y_2=x(st)^{\frac{\m(s,t)}2}$.
We see that $[x,y_1\join y_2]$ is a polygon.
When $W$ is finite, since $\Winf(W)$ is a lattice and is partial upper-polygonal, it is upper-polygonal.
If~$W$ is infinite but $\m(s,t)<\infty$ for all $s,t\in S$, then an upper bound for $y_1$ and $y_2$ always exists, namely $x(st)^{\frac{\m(s,t)}2}$, so $\Winf(W)$ is again upper-polygonal.
\end{proof}

\section{The $m$-weak order}\label{mweak sec}
We now consider the $m$-weak order more generally for $0\le m\le\infty$.

There is a well-defined injection $W\into\Bp$ given by taking any reduced word for an element of $W$ and interpreting the word as a product in $\Bp$.
We indicate this injection by $w\mapsto\boldsymbol{w}$ and write $\Bpred$ for the image of the injection.
This injection is a homomorphism of meet-semilattices and its image is isomorphic to the weak order on~$W$.
When $W$ is finite, we write $w_0$ for the longest element of $W$ (the unique maximal element of the weak order on $W$) and thus $\w_0$ for the corresponding element of~$\Bp$.
In any case, we write $e$ for the identity element in $W$ and thus $\e$ for the unique minimal element of $\Bp$.

For any $x\in\Bp$, there is a unique maximal element $\alpha(x)$ of $\set{a\in\Bpred:a\le x}$ \mbox{\cite[Proposition~2.1]{Michel}}.
When $W$ is finite, $\alpha(x)=x\meet\w_0$.
Let $\omega(x)$ be the unique element of $\Bp$ such that $x=\alpha(x)\omega(x)$.
The \newword{Garside factorization} or \newword{normal form} of $x$ is the unique factorization of the element as $\x_1\cdots\x_k$ defined recursively as follows:
If $x=\e$, then $k=0$, so that the factorization is empty.
If $x>\e$, then $\x_1=\alpha(x)$ and $\x_2\cdots\x_k$ is the Garside factorization of $\omega(x)$.
Each $\x_i$ is in $\Bpred$ and thus is the image of an element $x_i\in W$ with $x_i\neq e$.
The factors $\x_i$ are called the \newword{Garside factors} of~$x$.

\begin{example}\label{inf weak gar}
The labels on elements of $\Bp$ in Figure~\ref{inf weak fig} (Example~\ref{inf weak}) are the Garside factorizations of the corresponding elements, with dots separating the factors.
\end{example}

We quote an alternative definition of the Garside factorization in terms of descents.
A \newword{right descent} of $w\in W$ is an element $s\in S$ such that $\ell(ws)<\ell(w)$.
A \newword{left descent} is the same except $\ell(sw)<\ell(w)$.
Let $\des_R(w)$ be the set of right descents of $w$ and similarly $\des_L(w)$ the set of left descents. 
The \newword{Garside factorization} of an element of $\Bp$ is the unique factorization of the element as $\x_1\cdots\x_k$ such that each $\x_i$ is the image of an element $x_i\in W$ with $x_i\neq e$ and such that $\des_L(x_{i+1})\subseteq\des_R(x_i)$ for $i=1,\ldots,k-1$.
These two definitions are equivalent by \cite[Corollary~4.2]{Michel}.
The following lemma is \cite[Lemma~4.10]{Michel}.

\begin{lemma}\label{Michel downset}
Suppose $\g_1\cdots\g_k$ is the Garside factorization of some element ${g\in\Bp}$ and suppose $x\le g$ has $\ell$ Garside factors.
Then $\ell\le k$ and $x\le\g_1\cdots\g_\ell$.
\end{lemma}

For $0\le m\le\infty$, the \newword{$m$-weak order} or \newword{$m$-eralized weak order} $\Wm(W)$ is the subposet of $\Bp$ consisting of elements with at most $m$ Garside factors.
If $m=0$, then $\Wm(W)$ is the $1$-element poset $\set{\e}$.
The map $w\mapsto\w$ is an isomorphism from the usual (right) weak order $\Weak(W)$ on $W$ to the $1$-weak order $\Weak^{(1)}(W)$.
When~$W$ is finite and $m<\infty$, \cite[Proposition~2.11.4]{Cataland} says that $\Wm(W)$ is the interval $[\e,\w_0^m]$ in $\Winf(W)$, which is finite because $\Winf(W)$ is finitary.
Furthermore, in the case where $W$ is finite and $m<\infty$, $\Wm(W)$ is self-dual \cite[Theorem~2.11.5]{Cataland}.

\begin{figure}
\scalebox{0.67}{\includegraphics{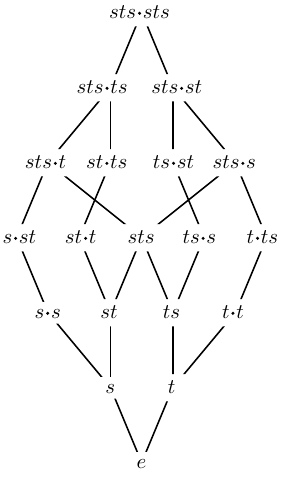}}\scalebox{0.67}{\includegraphics{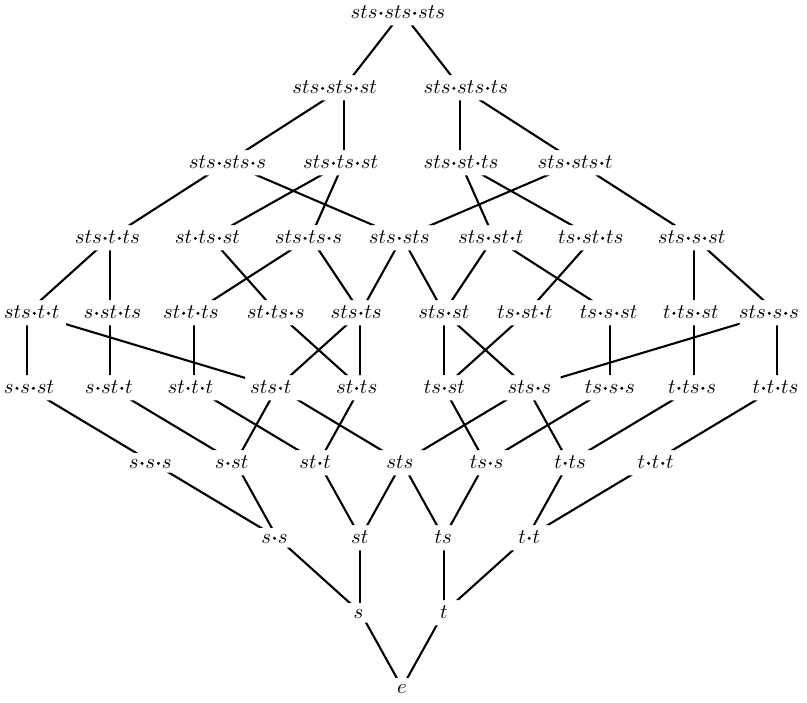}}
\caption{$\Weak^{(2)}(W)$ and $\Weak^{(3)}(W)$ for $W$ of type $A_2$}
\label{23weak fig}
\end{figure}

\begin{example}\label{23weak ex}
Figure~\ref{23weak fig} shows $\Weak^{(2)}(W)$ and $\Weak^{(3)}(W)$, with elements labeled by their Garside factorizations.
\end{example}

Recall that a \newword{downset} or \newword{order ideal} in a partially ordered set is a subset~$X$ such that if $a\in X$ and $b\le a$, then $b\in X$.
Note also that any downset in a meet-semilattice is a meet-sublattice.

\begin{proposition}\label{mWeak sub}
For $0\le m\le\infty$, $\Wm(W)$ is a downset and a partial join-sublattice of $\Winf(W)$.
\end{proposition}

\begin{proof}
The fact that $\Wm(W)$ is a downset is immediate from Lemma~\ref{Michel downset}.
To show that $\Wm(W)$ is a partial join-sublattice, suppose $x,y\in\Wm(W)$.
If $x\join y\not\in\Wm(W)$, then $x\join y$ has Garside factorization $\g_1\cdots\g_k$ with $k>m$.
Since $x$ has $m$ or fewer Garside factors and $x\le x\join y$, Lemma~\ref{Michel downset} says that $x\le\g_1\cdots\g_m$.
Similarly, $y\le\g_1\cdots\g_m$.
But then $\g_1\cdots\g_m<\g_1\cdots\g_k=x\join y$, and this contradiction shows that $x\join y\in\Wm(W)$.
\end{proof}

As an immediate consequence of Theorem~\ref{Bp meet} and Propositions~\ref{quot is lat} and~\ref{mWeak sub}, we have the following theorem.

\begin{theorem}\label{mWeak lat}
$\Wm(W)$ is a finitary, lower polygonal, partial upper-polygonal meet-semilattice and is polygonal if $\m(s,t)<\infty$ for all $s,t\in S$.
If $W$ is finite and $m<\infty$, then $\Wm(W)$ is a finite polygonal lattice.
\end{theorem}

Write $\Proj_m$ for the map that sets $\Proj_m(x)=x$ if $x\in\Wm(W)$, and otherwise sets $\Proj_m(x)$ to be the product of the first $m$ Garside factors of~$x$.
Then $\Proj_m(x)$ is the unique maximal element of $\Wm(W)\cap[\e,x]$ by Lemma~\ref{Michel downset}.
When~$W$ is finite, $\Proj_m(x)=x\meet\w_0^m$.
Combining Propositions~\ref{quot pidown}, \ref{quot partial}, and~\ref{mWeak sub}, we have the following theorem.

\begin{theorem}\label{mWeak hom} 
For $0\le m\le\infty$, $\Proj_m:\Winf(W)\to\Wm(W)$ is a surjective meet-homomorphism. 
\end{theorem}

Let $\Theta^\infty_m$ be the meet-congruence of $\Winf(W)$ associated to the surjective meet-homomorphism $\Proj_m:\Winf(W)\to\Wm(W)$.
Then $\Wm(W)$ is the set of bottom elements of $\Theta^\infty_m$-classes.

\begin{figure}
\scalebox{0.408}{
\includegraphics{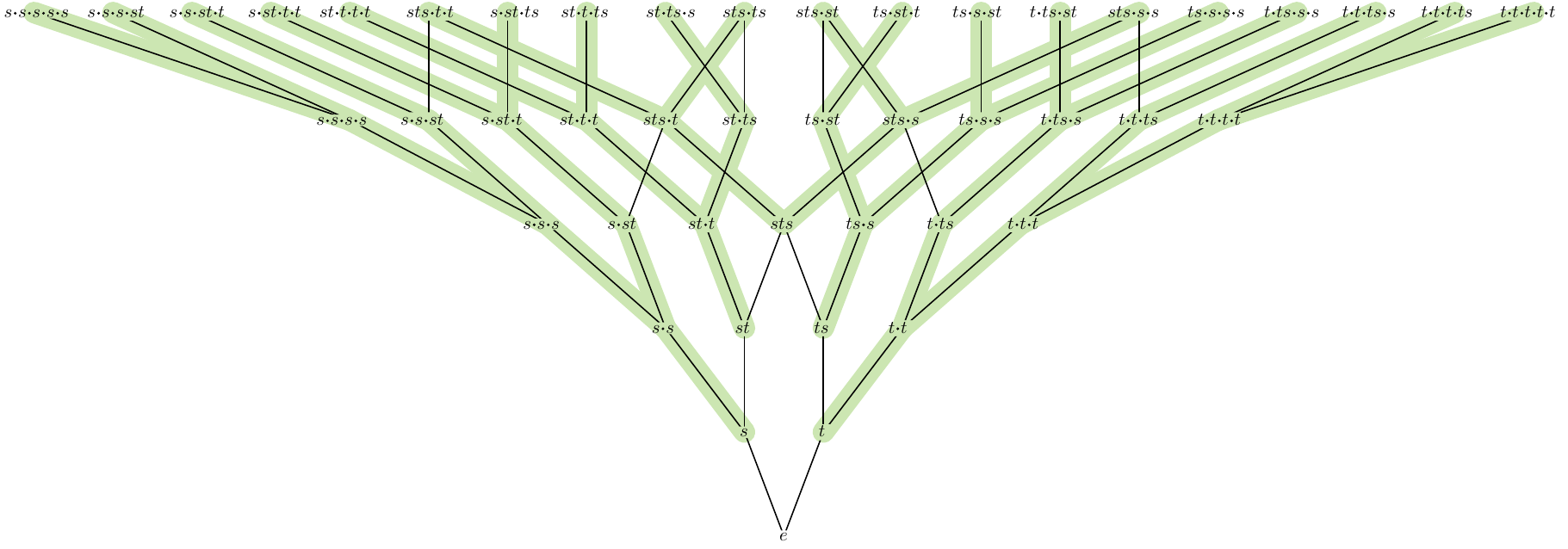}
}
\caption{$\Theta^\infty_1$ on part of $\Winf(W)$ for $W$ of type $A_2$}
\label{mWeak hom fig}
\end{figure}

\begin{example}\label{mWeak hom ex}
Figure~\ref{mWeak hom fig} shows part of the meet-congruence $\Theta^\infty_1$ on $\Winf(W)$ for $W$ of type $A_2$.
(Compare Figure~\ref{inf weak fig}.)
The meet-congruence is indicated by shading the contracted edges.
\end{example}

\begin{remark}\label{not semi}
The weak order on $W$ is semidistributive when $W$ is finite \cite{Barbut}
and every interval in the weak order is semidistributive in general (see \cite[Section~8]{typefree}).
However, $\Wm(W)$ typically does not inherit this property.
The self-duality of $\Wm(W)$ ensures that meet-semidistributivity and join-semidistributivity hold or fail together, and there are small examples (including Example~\ref{23weak ex}) that fail to be semidistributive.  
\end{remark}

\section{Lattice congruences of the $m$-weak order}
When $W$ is finite, lattice congruences are an important tool for studying the weak order on $W$ and related combinatorics. 
Despite the fact that $\Winf(W)$ is a lattice when $W$ is finite, the following theorem shows that lattice congruences of the weak order on $\Winf(W)$ are not interesting.  
Since the purpose of this section is to provide context for the meet-congruence results of the paper, and in order to avoid confusion with the similar machinery used in the paper for meet-forcing and meet-contraforcing in polygons, we will avoid reviewing the definition of (lattice) forcing in polygons.
This can be found in \cite[Section~9-6.1]{regions9}.

\begin{theorem}\label{no lattice cong}
If $W$ is finite and irreducible with $|S|>1$, then there are no nontrivial lattice congruences of $\Winf(W)$.
\end{theorem}
The assertion of the theorem is that there are only two lattice congruences of $\Winf(W)$:  The congruence with only one class and the congruence where every class is a singleton. 
The following lemma is used in the proof of Theorem \ref{no lattice cong}.

\begin{lemma} \label{contracted generators}
Let $W$ be finite and irreducible with $|S|>1$, and $\Theta$ be any lattice-congruence on $\Winf(W)$ such that $\e \equiv_\Theta \s$ for some $s \in S$.
Then $\Theta$ has only one congruence class.
\end{lemma}

\begin{figure}
\scalebox{0.74}{
\includegraphics{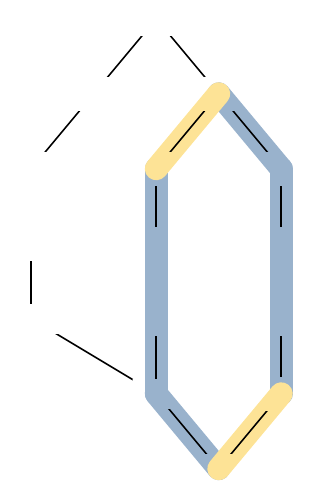}
\begin{picture}(0,0)
\put(-57,5){\Large$\e$}

\put(-89,41){\Large$\x_1$}
\put(-89,77){\Large$\x_2$}
\put(-85,93){\Large$\vdots$}
\put(-91,115){\Large$\x_{j-2}$}
\put(-91,151){\Large$\x_{j-1}$}

\put(-28,41){\Large$\y_1$}
\put(-28,77){\Large$\y_2$}
\put(-25,93){\Large$\vdots$}
\put(-30,115){\Large$\y_{j-2}$}
\put(-30,151){\Large$\y_{j-1}$}

\put(-71,185){\Large$\x_j = \y_j$}

\put(-154,77){\Large$\s \cdot \x_1$}
\put(-154,115){\Large$\s \cdot \x_2$}
\put(-145,130){\Large$\vdots$}
\put(-156,149){\Large$\s \cdot \x_{j-2}$}
\put(-128,185){\Large$\s \cdot \x_{j-1}$}

\put(-95,220){\Large$\s \cdot \x_j$}
\end{picture}
}

\caption{Polygons $[\e, \s \join \t]$ and $[\s, \s\s \join \s\t]$}
\label{prf trivial lattice cong}
\end{figure}

\begin{proof}   
Since $W$ is irreducible and $|S| > 1$, there exists some $t \in S$ with ${\m(s,t) > 2}$.
Further, since $\Winf(W)$ is polygonal, $[\e, \s \join \t]$ is a polygon.
Note that $\s \join \t = (\s\t)^{\frac{\m(\s,\t)}2} = (\t\s)^{\frac{\m(\s,\t)}2}$. 

Let $\x_0 = \e \covered \x_1 = \s \covered \x_2 = (\s\t)^1 \covered \cdots \covered \x_{j-1} = (\s\t)^{{\frac{\m(\s,\t) - 1}2}} \covered \x_j = \s \join \t$ and $\y_0 = \e \covered \y_1 = \t \covered \y_2 = (\t\s)^1 \covered \cdots \covered \y_{j-1} = (\t\s)^{{\frac{\m(\s,\t) - 1}2}} \covered \y_j = \s \join \t$ be the two distinct chains in $[e, \s \join \t]$.
By lattice forcing in polygons, contracting the bottom edge $\e \covered \s$ forces the opposite top edge $\y_{j-1} \covered \y_j$ and the side edges $\x_i \covered \x_{i+1}$ and $\y_i \covered \y_{i+1}$, for all $i \in \{1, \dots, j-2\}$, to be contracted. 
These contracted edges are illustrated in Figure~\ref{prf trivial lattice cong} with blue (dark gray) shading.
Now observe that there exists a polygon $[\s, \s\t \join \s\s]$ with $\s\t \join \s\s = \s \cdot \x_j$ and such that the two distinct chains in the polygon are $\x_1 \covered \x_2 \covered \cdots \covered \x_{j-1} \covered \x_j \covered \s \cdot \x_j$ and $\x_1 \covered \s \cdot \x_1 \covered \s \cdot \x_2 \covered \cdots \covered \s \cdot \x_{j-1} \covered \s \cdot \x_j$.
The bottom edge $\x_1 \covered \x_2$ and all the side edges of the form $\x_i \covered \x_{i+1}$ for all $i \leq j$ are already contracted in this polygon.

Hence, by lattice forcing in polygons, the one remaining side edge $\x_{j-1} \covered \x_j$ (among other edges) is also contracted.
Moreover, the edge $\x_{j-1} \covered \x_j$ is a top edge in the polygon $[\e, \s \join \t]$, so again by lattice forcing in polygons the opposite bottom edge $\e \covered \t$ is also contracted.
These are illustrated in Figure~\ref{prf trivial lattice cong} with yellow (light gray) shading. 
Thus, $\e \equiv_\Theta \t$, and since $W$ is irreducible, we can continue in this manner until we have shown that $\e \equiv_\Theta \s$ for all $s \in S$.  
Therefore, $\Join S \equiv_\Theta \e$.

Now suppose $x \in \Bp$.
We will show by induction on the length of $x$ in $\Bp$ that $x \equiv_\Theta \e$ and that there exists $y \in \Bp$ such that $x \covered y$ and $x \equiv_\Theta y$. 
If $x = \e$, then the claim holds by the hypothesis of the lemma.  
If $\ell(x) > 0$, then there exists $z \in \Bp$ such that $z \covered x$. 
Then by induction on the length, $z \equiv_\Theta \e$ and there exists $a \covers z$ such that $a \equiv_\Theta z$. 
Now since $\Winf(W)$ is an upho lattice, we can apply the results of the previous paragraph to the subposet induced by $\{z' \in \Winf(W) : z \leq z'\}$ to conclude that $\Join_{c \covers z} c \equiv_\Theta z$. 
Moreover, since rank$(W) > 1$, there exists $b \in \Bp$ such that $b \neq x$ and $b \covers z$.
Hence, $z \covered x < \Join_{c \covers z} c$, and thus there exists $y \in \Bp$ such that $x \covered y \leq \Join_{c \covers z} c$.
Furthermore, since $\Join_{c \covers z} c \equiv_\Theta z$, $x \equiv_\Theta y$ and $x \equiv_\Theta z$ by order convexity of the congruence-classes.
Therefore, $x \equiv_\Theta e$ by transitivity.
Consequently, we know that every $x \in \Bp$ is in the $\Theta$-class of $\e$.
In other words,~$\Theta$ has only one congruence class.
\end{proof}

\begin{proof}[Proof of Theorem~\ref{no lattice cong}]
Suppose $\Theta$ is a lattice congruence on $\Winf(W)$ with at least one class which is not a singleton. 
Then there exists $x$ such that $x \equiv_\Theta x\s$ for some $s \in S$.
Among all possibilities for $x$, choose $x$ to minimize $\ell(x)$.
Since $\Winf(W)$ is an upho lattice, applying Lemma~\ref{contracted generators} to the subposet induced by $\{a \in \Winf(W) : x \leq a\}$ implies that $x \equiv_\Theta a$ for all $a \ge x$. 

If $x > \e$, then there exists $z \covered x$.
Let $u \in S$ be such that $z \u = x$. 
Since $W$ is irreducible and $|S| > 1$, there exists $t \neq u \in S$ with $\m(s,t)>2$ such that $z \covered z\t$. 
Moreover, there exists a polygon $[z, x \join z\t]$ such that $z \covered z\u = x$ is a bottom edge and $z\u = x \covered x\t$ is a side edge. 
Since $\{a \in \Winf(W) : x \leq a\}$ is all in the same congruence-class, all of the edges above $x$ in the chain $x \covered x\t \covered \cdots \covered x \join z\t$ are contracted, including the the top edge. 
By lattice forcing in polygons, the opposite bottom edge $z \covered z\t$ is also contracted. 
Since $\ell(z) < \ell(x)$, this is a contradiction to the choice of $x$ which minimizes $\ell(x)$. 
Therefore, $x = \e$, and by Lemma~\ref{contracted generators}, we can conclude that $\Theta$ is a trivial lattice congruence with one congruence-class.
\end{proof}

Continuing in the case where $W$ is finite, if $m<\infty$, then $\Wm(W)$ admits nontrivial lattice congruences.
For example, there are a very large number of lattice congruences on $\Weak^{(1)}(W)$.
(See \cite[Section~9]{congruence}.)
On the other hand, for larger~$m$, there appear to be strong restrictions on lattice congruences, as illustrated by Example~\ref{lattice ex}.
We prove a modest result in that direction using ideas from the proof of Theorem~\ref{no lattice cong}.
This result leaves much room for improvement if needed.

\begin{proposition}\label{few lattice congs}
Suppose $W$ is finite and irreducible with $|S|>1$, $m<\infty$, $\Theta$~is a lattice congruence on $\Wm(W)$, and $x\in\Wm(W)$ has at most $m-2$ Garside factors.
If $x\equiv_\Theta x\s$ for some $s\in S$, then $x\w_0\equiv_\Theta\e$.
\end{proposition}

The hypothesis that $x$ has at most $m-2$ Garside factors implies that $x\w_0^2$ has at most $m$ Garside factors.

\begin{proof}
In the proof of Lemma~\ref{contracted generators}, we proved that if a congruence $\Psi$ on $\Winf(W)$ contracts $\e\covered\s$, then $\e\equiv_\Psi\w_0$.
The same proof works for a congruence $\Psi$ on $\Wm(W)$ as long as $m\ge2$.
One can then use the upho property of $\Winf(W)$ (as in the proof of Theorem~\ref{no lattice cong}) to prove a fact about $\Winf(W)$ that is much weaker than Theorem~\ref{no lattice cong}:
If $x\equiv_\Psi x\s$ for some $s\in S$, then $x\equiv_\Psi x\w_0$.
If $x$ has fewer than $m-2$ factors and $\Theta$ is a congruence on $\Wm(W)$ with $x\equiv_\Theta x\s$ for some $s\in S$, then the same proof goes through to show that $x\equiv_\Theta x\w_0$.

For any $z\le x$, Lemma~\ref{Michel downset} implies that $z$ also has at most $m-2$ Garside factors.
Thus if any $z\le x$ has $z\equiv_\Theta z\s$ for some $s\in S$, we can conclude that $z\equiv_\Theta z\w_0$.
The argument in Theorem~\ref{no lattice cong} still serves to show that $x\equiv_\Theta\e$, with one modification:
Instead of using Lemma~\ref{contracted generators} and the upho property, we use the fact that $z\equiv_\Theta z\w_0$ whenever $z\le x$ and $z\equiv_\Theta z\s$ for some $s$.
\end{proof}

\begin{corollary}\label{very few lattice congs}
Suppose $W$ is finite and irreducible with $|S|>1$, $3\le m<\infty$, and~$\Theta$ is a lattice congruence on $\Wm(W)$.
If $\Theta$ contracts an edge $x\covered y$ such that $x\le\w_0^{m-2}$ or $y\ge\w_0^2$, then $\Theta$ has only one class.
\end{corollary}
\begin{proof}
Since $\Wm(W)$ is self-dual and since the two hypotheses $x\le\w_0^{m-2}$ and $y\ge\w_0^2$ are dual to each other, we need only prove the case where $x\le\w_0^{m-2}$.
In this case, Proposition~\ref{few lattice congs} shows that $x\w_0\equiv_\Theta\e$.
If $x<\w_0^{m-2}$, then some $x'\covers x$ has $x'\le\w_0^{m-2}$, and since $x\w_0\equiv_\Theta x$, also $x'\equiv_\Theta x$.
Furthermore, since $|S|>1$ and $x\w_0\equiv_\Theta x$, also there exists an edge $x'\covered y'$ contracted by~$\Theta$.
Therefore, Proposition~\ref{few lattice congs} shows that $x'\w_0\equiv_\Theta\e$.
Continuing in this way, we eventually see that $\Theta$ contracts some edge $\w_0^{m-2}\covered z$ and conclude by Proposition~\ref{few lattice congs} that $\w_0^{m-1}\equiv_\Theta\e$.

Since $m\ge 3$, we have $\w_0^{m-1}\ge\w_0^2$.
Since $\w_0^{m-1}\equiv_\Theta\e$, arguing dually to the paragraph above, we conclude that $\w_0^1\equiv_\Theta\w_0^m$.
Therefore, $\e\equiv_\Theta\w_0^m$, so that~$\Theta$ has only one class.
\end{proof}

\begin{example}\label{lattice ex}
When $W$ is of type $A_2$, there are only four edges of $\Weak^{(2)}$ that can be contracted to generate a lattice congruence with more than one class.
These edges are shaded in the left picture of Figure~\ref{23lattice fig}.
Indeed, these edges can all be contracted together to generate a nontrivial lattice congruence, or any subset of them can be contracted.
Thus there are 17 lattice congruences of $\Weak^{(2)}(W)$, 15 nontrivial.

\begin{figure}
\scalebox{0.67}{\includegraphics{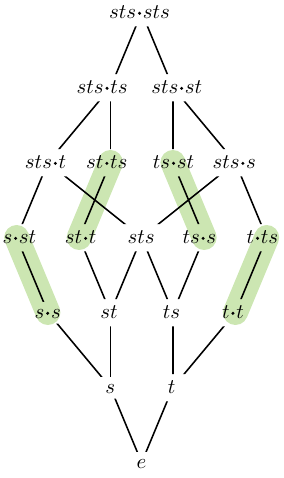}}\scalebox{0.67}{\includegraphics{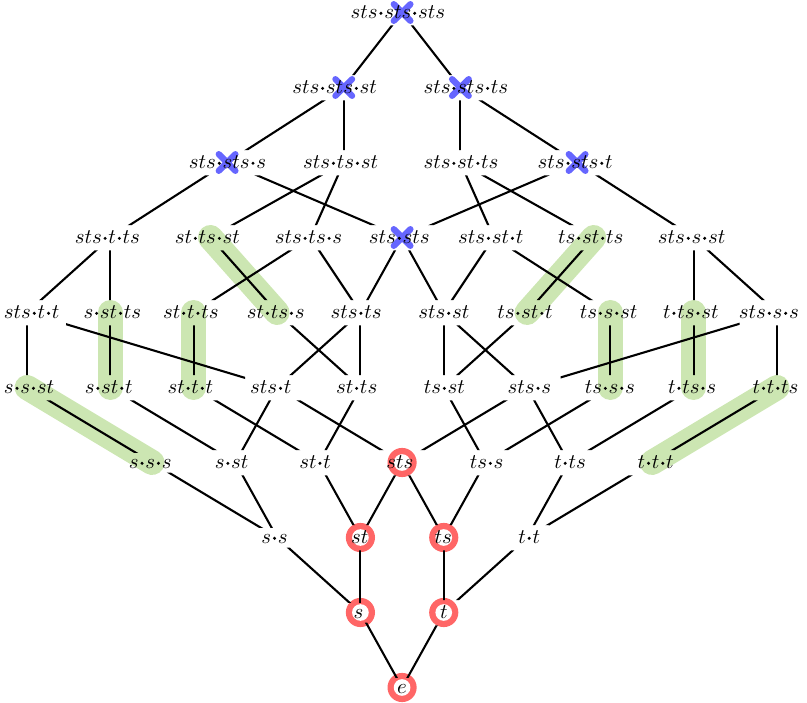}}
\caption{Non-trivial lattice congruences on the $m$-weak order}
\label{23lattice fig}
\end{figure}
Continuing with $W$ of type $A_2$, the nontrivial lattice congruences of $\Weak^{(3)}(W)$ are precisely those generated by contracting nonempty subsets of the set of eight edges shaded in the right picture of Figure~\ref{23lattice fig}.
The picture also illustrates this case of Corollary~\ref{very few lattice congs}.
Circles mark elements $x\le\w_0$ and crosses mark elements $y\ge\w_0^2$.
Thus Corollary~\ref{very few lattice congs} says that any edge up from a circled element or down from a crossed element generates a congruence with one class.
There are many additional edges that also generate congruences with one class.
\end{example}

\section{Parabolic meet-congruences}\label{para sec}
Suppose $J\subseteq S$.
The subgroup $W_J$ generated by $J$ is called a \newword{(standard) parabolic subgroup} of $W$.
The pair $(W_J,J)$ is again a Coxeter system.
In the case where $W$ is finite, there is a lattice congruence~$\Theta_J$ on $W$ whose bottom elements are the elements $W_J$.
The lattice congruence $\Theta_J$ is the smallest lattice congruence contracting all edges $e\covered s$ such that $s\in S\setminus J$.
By contrast, when $m>1$, the smallest lattice congruence of $\Wm(W)$ contracting all edges $\e\covered\s$ such that $s\in S\setminus J$ is way too large, in light of Proposition~\ref{few lattice congs}.
Instead, we will see that the right object is a meet-congruence.

Write $\Bp_J$ for the submonoid of $\Bp$ generated by $J$ and $\Winf(W_J)$ for the subposet of $\Winf(W)$ induced by $\Bp_J$.
Define $\Wm(W_J)$ exactly as we defined $\Wm(W)$, as the subposet of $\Winf(W_J)$ induced by elements with at most $m$ Garside factors.

\begin{proposition}\label{mWeak J}
For $0\le m\le\infty$,  $\Wm(W_J)$ is a downset of $\Wm(W)$ and a partial join-sublattice of $\Wm(W)$.
If $W$ is finite, then $\Wm(W_J)$ is a sublattice of $\Wm(W)$.
\end{proposition}
\begin{proof}   
We start with the case $m=\infty$.
It is apparent from the definition of $\Bp$ that if $x\in\Bp_J$, then every word for $x$ consists only of letters in~$J$.
It follows that $\Winf(W_J)$ is a downset of $\Winf(W)$.
Suppose $x\in\Bp_J$ and ${s\neq t\in\Bp_J}$ and suppose $xs\join xt$ exists in $\Winf(W)$.
As shown in the proof of Theorem~\ref{Bp meet}, $xs\join xt=x(st)^{\frac{\m(s,t)}2}$, which is in $\Bp_J$.
We have verified the condition of Lemma~\ref{partial u-p partial join}, so $\Winf(W_J)$ is a partial join-sublattice.
When $W$ is finite, $\Winf(W)$ is a lattice by Theorem~\ref{Bp meet}, and thus $\Winf(W_J)$ is a join-sublattice.
Since $\Winf(W_J)$ is a downset, it is a meet-sublattice in any case.
Because $\Wm(W_J)=\Wm(W)\cap\Winf(W_J)$, the case for $m<\infty$ now follows by Proposition~\ref{mWeak sub}.
\end{proof}

As a consequence of Proposition~\ref{mWeak J}, given $x\in\Bp$, there is a unique maximal element of $\Bp_J\cap\set{a\in\Bp:a\le x}$, namely the join of $\Bp_J\cap\set{a\in\Bp:a\le x}$ in $\Winf(W)$.
We write $x_J$ for this unique maximal element.

Combining Proposition~\ref{mWeak J} with Theorem~\ref{quot partial} and Proposition~\ref{quot pidown}, we obtain the following theorem.

\begin{theorem}\label{para Bp}
For $0\le m\le\infty$, the map $x\mapsto x_J$ restricts to is a surjective meet-homomorphism from $\Wm(W)$ onto $\Wm(W_J)$.
\end{theorem}

We write $\Theta_J^{(m)}$ for the meet-congruence on $\Wm(W)$ corresponding to the surjective meet-homomorphism $x\mapsto x_J$.
If $W_J$ is finite, then we write $w_0(J)$ for the longest element of $W_J$ and thus $\w_0(J)$ for the corresponding element of $\Bp_J$.

\begin{figure}
\scalebox{0.408}{
\includegraphics{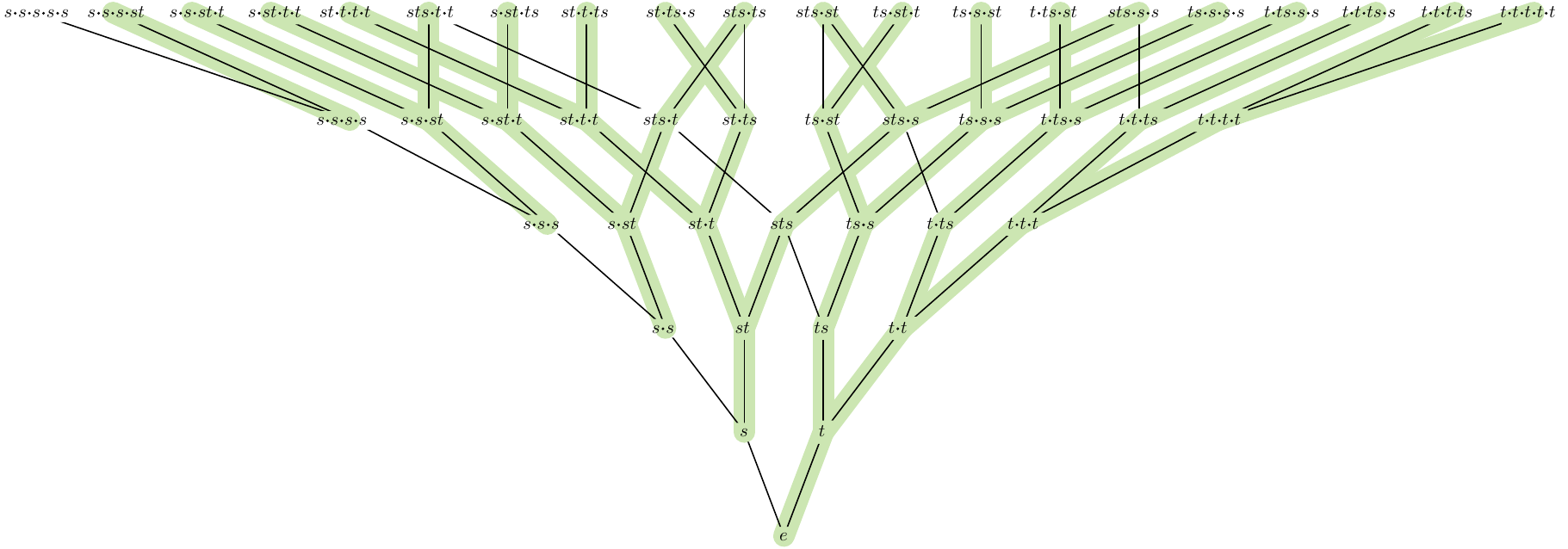}
}
\caption{$\Theta_\set{s}^{(\infty)}$ on part of $\Winf(W)$ for $W$ of type $A_2$}
\label{singleton J fig}
\end{figure}

\begin{figure}
\scalebox{0.72}{\includegraphics{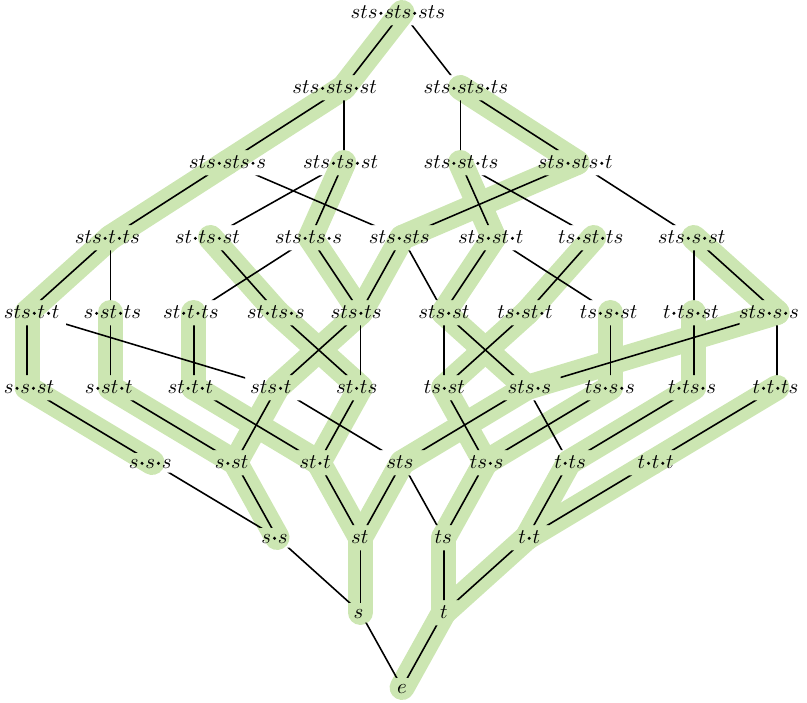}}
\caption{$\Theta_\set{s}^{(m)}$ on $\Weak^{(3)}(W)$ for $W$ of type $A_2$}
\label{singleton J m3 fig}
\end{figure}

\begin{example}\label{singleton J}
Figure~\ref{singleton J fig} shows part of $\Theta_J^{(\infty)}$ and Figure~\ref{singleton J m3 fig} shows $\Theta_J^{(3)}$ for $J=\set{s}$ and $W$ of type $A_2$.
The meet-congruences are indicated by shading contracted edges. 
\end{example}

\begin{theorem}\label{para m finite}  
Suppose $W_J$ is finite and $m<\infty$.
\begin{enumerate}[label=\bf\alph*., ref=\alph*]
\item
If $x\in\Wm(W)$, then $x_J=x\meet\w_0(J)^m$.
\item \label{para m ji}
If $W$ is finite, $\Theta_J^{(m)}$ is the smallest meet-congruence with ${\w_0^m\equiv\w_0(J)^m}$.  
\end{enumerate}
\end{theorem}
\begin{proof}
Suppose $W_J$ is finite.
Proposition~\ref{mWeak J} says that $\Wm(W_J)$ is a downset in $\Wm(W)$, which in turn is a downset in $\Bp$.
This downset is the interval $[\e,\w_0(J)^m]$.
If $x\in\Wm(W)$, then $x_J$ is by definition the unique maximal element of $\Bp_J\cap[\e,x]$ that is in $\Wm(W)$, so it is also the unique maximal element of $\Wm(W)\cap\Bp_J\cap[\e,x]=[\e,\w_0(J)^m]\cap[\e,x]$.
This is $x\meet\w_0(J)^m$.

Suppose $W$ is finite, so that $W_J$ is also finite.
Since $\Wm(W_J)$ is the interval $[\e,\w_0(J)^m]$ in $\Wm(W)=[\e,\w_0^m]$ by Proposition~\ref{mWeak J}, we have ${\w_0(J)^m\le\w_0^m}$.
Thus $(\w_0(J)^m)_J=\w_0(J)^m=(\w_0^m)_J$, so $\w_0^m\equiv\w_0(J)^m$ modulo~$\Theta_J$.
Let $\Theta$ be any meet-congruence with $\w_0^m\equiv\w_0(J)^m$.
Suppose $x,y\in\Wm(W)$ have $x\equiv y$ modulo~$\Theta_J$, meaning that $x_J=y_J$, or in other words $x\meet\w_0(J)^m=y\meet\w_0(J)^m$.
Then $x=x\meet\w_0^m\equiv x\meet\w_0(J)^m=y\meet\w_0(J)^m\equiv y\meet\w_0^m=y$ modulo~$\Theta$.
We see that $\Theta\ge\Theta_J$ in $\meetCon(\Wm(W))$.
\end{proof}

\section{Meet-quotients that decrease $m$}\label{decrease sec}  
For $0\le m\le k<\infty$, we consider two meet-congruences on $\Wk(W)$ whose associated quotients are $\Wm(W)$.
One of these can only be constructed when~$W$ is finite and for the other, we only prove results when $W$ is finite.

Since $\Wk(W)$ is a meet-sublattice of $\Winf(W)$, in light of Theorem~\ref{mWeak hom}, the map $\Proj_m$ retricts to a surjective meet-homomorphism from $\Wk(W)$ to $\Wm(W)$.
Let $\Theta_m^k$ be the associated meet-congruence on $\Wk(W)$, with $x\equiv y$ if and only if $\Proj_m(x)=\Proj_m(y)$.

\begin{proposition}\label{del m}
Suppose $W$ is finite and $0\le m<k<\infty$.
\begin{enumerate}[label=\bf\alph*., ref=\alph*]
\item \label{del m edges}
$\Theta_m^k$ is the smallest meet-congruence on $\Wk(W)$ that contracts all edges of the form ${x\covered\w_0^j}$ for $m<j\le k$.
\item \label{del m join}
$\Theta_m^k = \Join\set{\JIconm x{\w_0^j}:m<j\le k,\,x\covered\w_0^j}$.
\item \label{del m poly edges}
$\edges(\Theta_m^k)$ is the smallest set of edges of $\Wk(W)$ that contains all edges of the form ${x\covered\w_0^j}$ for $m<j\le k$ and is closed under meet-forcing in polygons and transitively closed in polygons.
\item \label{del m w0}
$\Theta_m^k$ is the smallest meet-congruence on $\Wk(W)$ with $\w_0^m\equiv\w_0^k$.
\item \label{del m equiv}
$x\equiv y$ modulo $\Theta_m^k$ if and only if $x\meet\w_0^m=y\meet\w_0^m$.
\end{enumerate}
\end{proposition}
\begin{proof}
Assertion~\ref{del m equiv} is the definition of $\Theta_m^k$ combined with the fact that if $W$ is finite, then $\Proj_m(x)=x\meet\w_0^m$.

By Assertion~\ref{del m equiv}, we see immediately that $\w_0^m\equiv\w_0^k$ modulo $\Theta_m^k$.
On the other hand, suppose $\Theta$ is a meet-congruence with $\w_0^m\equiv_\Theta\w_0^k$.
Then for any $x\in\Wk(W)$, we have $x=x\meet\w_0^k\equiv_\Theta x\meet\w_0^m$.
Thus if $x\meet\w_0^m=y\meet\w_0^m$, then $x\equiv_\Theta y$.
We see that $\Theta_m^k\le\Theta$.
This is Assertion~\ref{del m w0}.

Finally, all edges of the form ${x\covered\w_0^j}$ for $m<j\le k$ are in the interval $[\w_0^m,\w_0^k]$ and thus are contracted by $\Theta_m^k$, by Assertion~\ref{del m w0}.
On the other hand, if $\Theta$ is a meet-congruence that contracts all of those edges, then for all $j$ with $m<j\le k$, we have ${\w_0^{j-1}=\Meet\set{x\in\Wk(W):x\covered\w_0^j}\equiv_\Theta\w_0^j}$.
By transitivity, $\w_0^m\equiv_\Theta\w_0^k$, so $\Theta_m^k\le\Theta$ by Assertion~\ref{del m w0}.
This is Assertion~\ref{del m edges}.
Assertion~\ref{del m join} is a restatement of Assertion~\ref{del m edges} in the language of completely join-irreducible meet-congruences and Assertion~\ref{del m poly edges} follows from Assertion~\ref{del m edges} by Theorems~\ref{mc and lp forcing} and~\ref{mWeak lat}.
\end{proof}

\begin{figure}
\scalebox{0.72}{\includegraphics{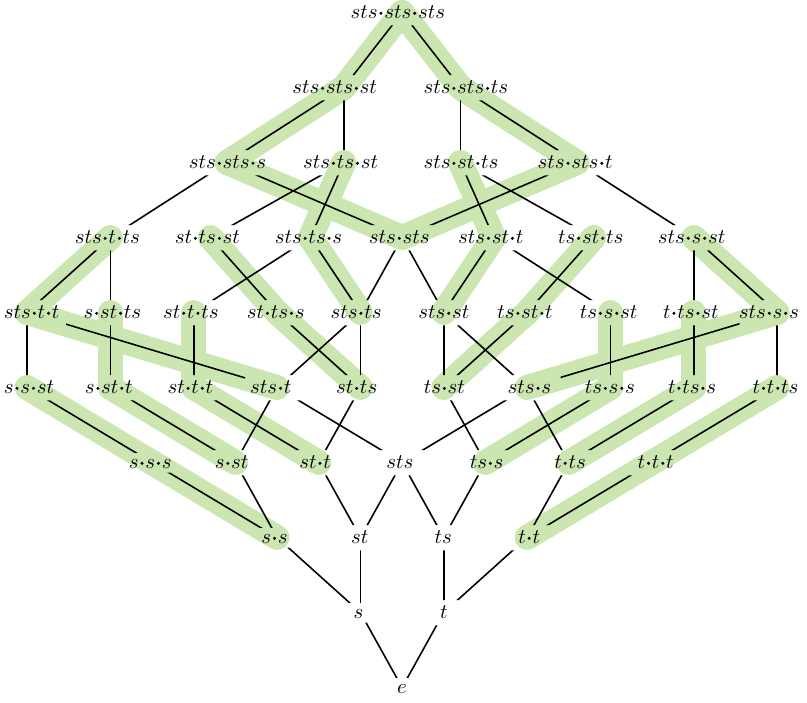}}
\caption{$\Theta_2^3$ on $\Weak^{(3)}(W)$ for $W$ of type $A_2$}
\label{3 down to 2 fig}
\end{figure}

\begin{example}\label{3 down to 2}
Figure~\ref{3 down to 2 fig} shows the meet-congruence  $\Theta_2^3$ on $\Weak^{(3)}(W)$ for $W$ of type~$A_2$.
The meet-congruence is indicated by shading contracted edges.
\end{example}

\pagebreak[1]

To describe the second construction of a meet-congruence on $\Wk(W)$ whose associated quotient is $\Wm(W)$, we first construct a family of surjective meet-homomorphisms from $\Winf(W)$ to itself.
Fix an element $z\in\Winf(W)$ and define $\delta_z:\Winf(W)\to\Winf(W)$ by 
\[\delta_z(x)=\begin{cases}
x'&\text{if }x=zx'\\
\e&\text{if }x\not\ge z.
\end{cases}\]
Define $\Theta_z^\delta$ to be the equivalence relation on $\Winf(W)$ with $x\equiv y$ if and only if $\delta_z(x)=\delta_z(y)$.
There is exactly one $\Theta_z^\delta$-class that is not a singleton, and that class contains every element of $\Winf(W)$ that is not strictly greater than $z$.
Let $\pidown^z$ be the map 
\[\pidown^z(x)=\begin{cases}
x&\text{if }x>z\\
\e&\text{if }x\not>z.
\end{cases}\]

\begin{proposition}\label{delta z}
$\delta_z$ is a surjective meet-homomorphism from $\Winf(W)$ to itself.
The corresponding meet-congruence on $\Winf(W)$ is $\Theta_z^\delta$ and the projection sending an element to the bottom of its $\Theta_z^\delta$-class is $\pidown^z$.
\end{proposition}
\begin{proof}
Any $x\in \Winf(W)$ is $\delta_z(zx)$, so the map $\delta_z$ is surjective.
Now suppose $x,y\in \Winf(W)$.
If $x=zx'$ and $y=zy'$, then $x\meet y=z(x'\meet y')$, so $\delta_z(x)\meet\delta_z(y)=x'\meet y'=\delta_z(x\meet y)$.
Otherwise, $x\meet y\not\ge z$, so $\delta_z(x\meet y)=\e$ and one or both of $\delta_z(x)$ or $\delta_z(y)$ is $\e$.
Thus $\delta_z(x)\meet\delta_z(y)=\delta_z(x\meet y)$ in any case.
By definition, $\Theta_z^\delta$ is the corresponding meet-congruence, and the description above of the $\Theta_z^\delta$-classes implies immediately that $\pidown^z$ is the associated projection.
\end{proof}

If $W$ is finite, then for any $m$,  by Proposition~\ref{delta z}, the map $\delta_{\w_0^m}$ is a surjective meet-homomorphism from $\Winf(W)$ to itself.
The corresponding meet-congruence is~$\Theta_{\w_0^m}^\delta$ and the corresponding projection is $\pidown^{\w_0^m}$.

\begin{proposition}\label{nabla m}  
Suppose $W$ is finite and $0\le m<k<\infty$.
Then the restriction of~$\delta_{\w_0^{k-m}}$ is a surjective meet-homomorphism from $\Wk(W)$ to $\Wm(W)$.
The corresponding meet-congruence on $\Wk(W)$ is the restriction of $\Theta_{\w_0^{k-m}}^\delta$ and the corresponding projection is the restriction of~$\pidown^{\w_0^{k-m}}$.
\end{proposition}
\begin{proof}
If $\x_1\cdots \x_p$ is the Garside factorization of an element of $\Winf(W)$, then
\[\delta_{\w_0^{k-m}}(\x_1\cdots\x_p)=\begin{cases}
\e&\text{if }p<k-m\text{ or if }\x_1\cdots\x_{k-m}<\w_0^{k-m}\\
\x_{k-m+1}\cdots \x_p&\text{if }\x_1\cdots\x_{k-m}=\w_0^{k-m}.
\end{cases}\]
Thus the restriction of $\delta_{\w_0^{k-m}}$ to $\Wk(W)$ is a surjective map onto $\Wm(W)$.
The remainder of the proposition follows by Propositions~\ref{mWeak sub} and~\ref{delta z}.
\end{proof}

\begin{figure}
\scalebox{0.72}{\includegraphics{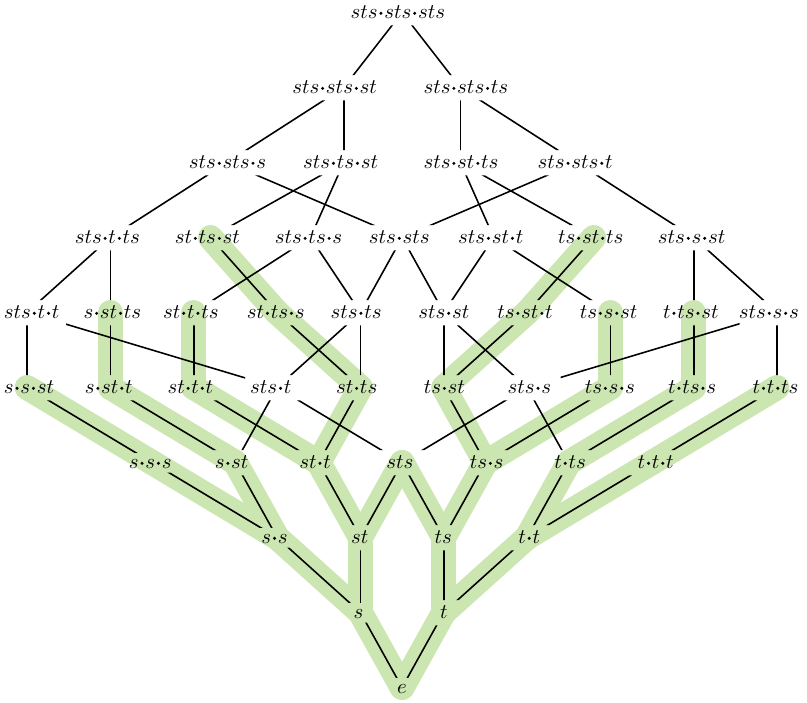}}
\caption{$\Theta_{\w_0}^\delta$ on $\Weak^{(3)}(W)$ for $W$ of type $A_2$}
\label{3 up to 2 fig}
\end{figure}

\begin{example}\label{3 up to 2}
Figure~\ref{3 up to 2 fig} shows the meet-congruence $\Theta_{\w_0}^\delta$ on $\Weak^{(3)}(W)$ for $W$ of type $A_2$.
The meet-congruence is indicated by shading contracted edges.
\end{example}

\section{$m$-Cambrian meet-congruences}\label{mCamb sec}
The $m$-Cambrian lattice was defined by Stump, Thomas, and Williams~\cite{Cataland} as a sublattice of the $m$-weak order.
Here we point out the existence of a meet-congruence $\Theta_c^{(m)}$ on the $m$-weak order such that the $m$-Cambrian lattice is the set of bottom elements of $\Theta_c^{(m)}$-classes.

Fix a Coxeter group $W$ and Coxeter element~$c$.
Stump, Thomas, and Williams extended the definition~\cite[Section~2]{sortable} of $c$-sorting words and $c$-sortable elements in~$W$ to $c$-sortable elements of $\Weak^m(W)$ for $m\le\infty$ and~$W$ finite.
(See \cite[Section~6.1]{Cataland} and, for $m=\infty$, \cite[Section~9.5]{Cataland}.)
In this section, we allow $W$ to be infinite in the definitions, but restrict to finite~$W$ in all results about meet-congruences.

Fix some reduced word $s_1\cdots s_n$ for $c$ and let $c^\infty$ be the infinite word
\[c^\infty=s_1\cdots s_n|s_1\cdots s_n|s_1\cdots s_n|\cdots\,.\]
The symbols ``$|$'' are for convenience, allowing us to identify subwords of $c^\infty$ with sequences of subsets of $S$.
The \newword{$c$-sorting word} for $w\in\Bp$ is the subword of $c^\infty$ that is lexicographically leftmost (as a sequence of positions in $c^\infty$) among subwords that are words for $w$.
An element $w\in\Bp$ is \newword{$c$-sortable} if and only if the sequence of subwords corresponding to its $c$-sorting word is nested, with each later subset in the sequence contained in or equal to the previous subset.
Said another way:
Take the $c$-sorting word for $w$ as it sits as the lexicographically leftmost subword of $c^\infty$; some letters of $c^\infty$ are included and some are skipped.
The element $w$ is $c$ sortable if and only if, for all $s\in S$, if some instance of $s$ is skipped, then all instances of~$s$ that are further right are also skipped.
Since different reduced words for $c$ are related by transposing letters that commute, one easily sees that the property of being $c$-sortable depends (as the name suggests) only on $c$, not on the choice of reduced word for $c$ chosen to define $c^\infty$.

We say that $s\in S$ is \newword{initial in $c$} if there is a reduced word for $c$ having $s$ as its first letter (or equivalently, $s\le c$ in the weak order).
Let $\br{s}$ stand for $S\setminus\set{s}$. 
If~$s$ is initial in $c$, then $sc$ is a Coxeter element of $W_\br{s}$ and $scs$ is a Coxeter element of~$W$.
The following two lemmas are immediate from the definition.
(Compare \cite[Lemmas~2.4, 2.5]{sortable} and \cite[Proposition~6.2.1]{Cataland}.)

\begin{lemma}
\label{sc}
Suppose~$s$ is an initial letter of~$c$ and $w$ is an element of $\Bp$ with $s\not\le w$.
Then~$w$ is $c$-sortable if and only if it is an $sc$-sortable element of~$\Bp_{\br{s}}$.
\end{lemma}

\begin{lemma}
\label{scs}
Suppose~$s$ is an initial letter of~$c$ and $w$ is an element of $\Bp$ with $s\le w$, specifically $w=sw'$.
Then~$w$ is $c$-sortable if and only if $w'$ is $scs$-sortable.
\end{lemma}

Lemmas~\ref{sc} and~\ref{scs} completely determine the set of $c$-sortable elements, by induction on $\ell(w)$ and $|S|$.
Using a similar recursion, we now define a map $\pidown^c$ on~$\Bp$ that extends the domain of the map in \cite[(3.1)]{sort_camb} from $W$ to $\Bp$.
First, define $\pidown^c(\e)=\e$.
If $s$ is initial in~$c$, define
\[\pidown^c(w)=\begin{cases}
s\cdot\pidown^{scs}(w')&\text{if }w=sw',\text{ or}\\
\pidown^{sc}(w_{\br{s}})&\text{if }s\not\le w.
\end{cases}
\]
Here, since $sc$ is a Coxeter element of the parabolic subgroup $W_\br{s}$, the notation $\pidown^{sc}$ refers to the map on $\Bp_\br{s}$.
The following proposition extends \cite[Proposition~3.2]{sort_camb} and \cite[Corollary~6.2]{typefree} from $W$ to $\Bp$.

\begin{proposition}\label{pidown max}
Let $W$ be a finite Coxeter group and fix a Coxeter element~$c$.
For each $x\in\Bp$, $\pidown^c(x)$ is the unique maximal $c$-sortable element weakly below~$x$.
\end{proposition}
Although the definition of $\pidown^c$ depends, at every step, on the choice of an initial letter of a Coxeter element, Proposition~\ref{pidown max} shows that $\pidown^c$ depends only on $c$.
To prove Proposition~\ref{pidown max}, we will need the following lemma, which is the case $k=1$ of part of \cite[Theorem~6.5.3]{Cataland}, and which in turn extends \cite[Lemma~2.9]{sort_camb} from $W$ to $\Winf(W)$.

\begin{lemma}\label{s join}
Let $W$ be a finite Coxeter group and fix a Coxeter element~$c$.
Suppose~$s$ is initial in~$c$ and $x\in\Bp_{\br{s}}$ is $sc$-sortable.
Then $s\join x$ is $c$-sortable.
\end{lemma}

\begin{proof}[Proof of Proposition~\ref{pidown max}]
Suppose~$s$ is initial in~$c$.
If $w=sw'$, then by induction on~$\ell(w)$, $\pidown^{scs}(w')$ is the unique maximal $scs$-sortable element weakly below $w'$. 
Therefore ${s\cdot\pidown^{scs}(w')}$ is weakly below~$w$ and is $c$-sortable by Lemma~\ref{scs}.
Suppose $x$ is a $c$-sortable element of~$\Bp$ that is below~$w$.  
If $x=sx'$, then $x'$ is an $scs$-sortable element below $w'$, and therefore~$x'$ is below $\pidown^{scs}(w')$, so that~$x$ is below $s\cdot\pidown^{scs}(w')=\pidown^c(w)$.
If $s\not\le x$, then Lemma~\ref{sc} says that $x$ is an $sc$-sortable element of $\Bp_\br{s}$.
Lemma~\ref{s join} says that $x\join s$ is $c$-sortable.
But $s\le x\join s\le w$, so by the previous case, $x\join s\le\pidown^c(w)$, so $x\le\pidown^c(w)$.

If $s\not\le w$ then any $c$-sortable element $x$ below $w$ has $s\not\le x$, and therefore $x$ is an $sc$-sortable element of~$\Bp_{\br{s}}$ by Lemma~\ref{sc}.
In particular, $x\le w_{\br{s}}$.
By induction on $|S|$, $\pidown^c(w)=\pidown^{sc}(w_{\br{s}})$ is the unique maximal element below $w_\br{s}$.
\end{proof}

The following theorem also serves to define the \newword{$m$-eralized $c$-Cambrian meet-congruence} $\Thcm$ for $m\le\infty$ and, in light of Proposition~\ref{quot is lat}, justifies the term \newword{$m$-eralized $c$-Cambrian lattice} for the subposet $\Cambm(W,c)$ of $\Wm(W)$ induced by the $c$-sortable elements in $\Wm(W)$.

\begin{theorem}\label{mCamb mc}
Let $W$ be a finite Coxeter group, fix a Coxeter element $c$, and take $0\le m\le\infty$.  
\begin{enumerate}[label=\bf\alph*., ref=\alph*]
\item \label{mCamb mc exists}
There exists a meet-congruence $\Thcm$ on $\Wm(W)$ such that the elements of $\pidown^{\Thcm}(\Wm(W))$ are the $c$-sortable elements in $\Wm(W)$.
\item \label{mCamb pidown}
The map $\pidown^{\Thcm}$ coincides with the restriction of $\pidown^c$ to $\Wm(W)$.
\item \label{mCamb meet semi}
The subposet $\Cambm(W,c)$ of $\Wm(W)$ induced by the $c$-sortable elements is a lattice, and in fact, a join-sublattice of $\Wm(W)$.
\item \label{restrict pidown}
The restriction of $\pidown^c$ is a meet-homomorphism from the $m$-weak order $\Wm(W)$ to the $m$-eralized $c$-Cambrian lattice $\Cambm(W,c)$.
\end{enumerate}
\end{theorem}
\begin{proof}
Proposition~\ref{pidown max} says that, for any $x\in\Wm(W)$, there is a unique largest $c$-sortable element below~$x$. 
Thus  Proposition~\ref{quot partial}.\ref{qp1} implies Assertion~\ref{mCamb mc exists} and also, since $\Wm(W)$ is a lattice, Assertion~\ref{mCamb meet semi}.
Then Proposition~\ref{quot partial}.\ref{qp2} and Proposition~\ref{pidown max} combine to prove Assertion~\ref{mCamb pidown}, and finally Proposition~\ref{quot pidown} implies Assertion~\ref{restrict pidown}.
\end{proof}

\begin{remark}\label{they did it}
Stump, Thomas, and Williams proved something stronger than Theorem~\ref{mCamb mc}.\ref{mCamb meet semi}, namely that $\Cambm(W,c)$ is a \emph{sublattice} of $\Wm(W)$.
(See \cite[Theorem~6.2.6]{Cataland}.)
Our proof of Theorem~\ref{mCamb mc}.\ref{mCamb meet semi} can in one sense be thought of as a new proof for a part of that result.
What is new in Theorem~\ref{mCamb mc} is the map $\pidown^c$ and the connection to meet-congruences.
On the other hand, our proof is somewhat similar to the arguments in~\cite{Cataland} and uses a powerful tool from~\cite{Cataland} (Lemma~\ref{s join}, which is used via Proposition~\ref{pidown max}).
\end{remark}

\begin{figure}
\scalebox{0.67}{\includegraphics{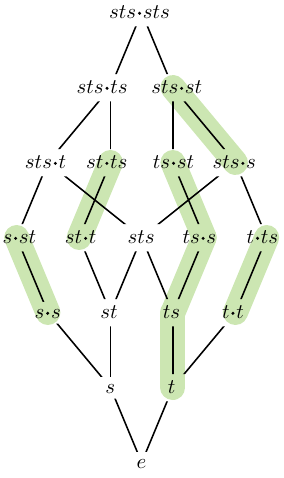}}\scalebox{0.67}{\includegraphics{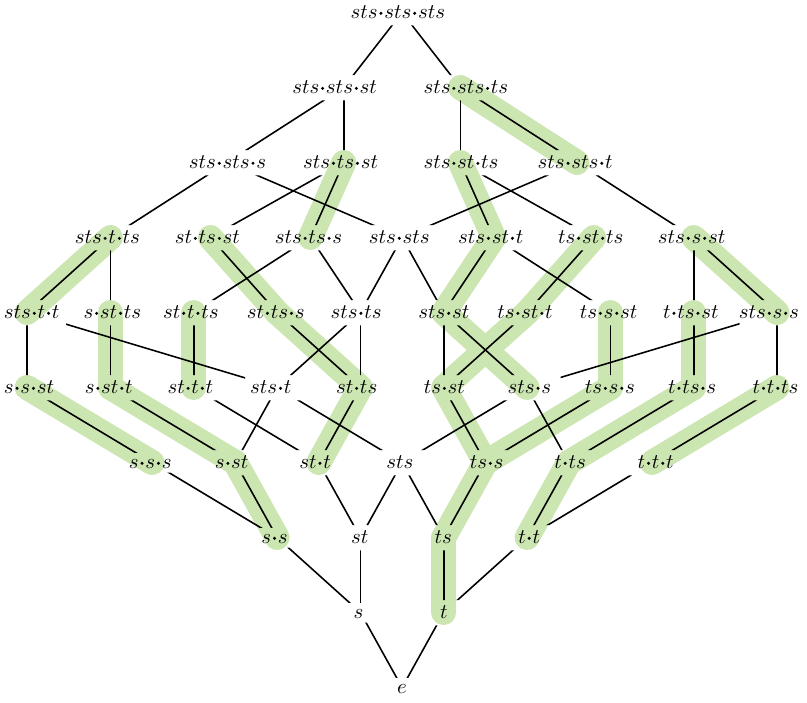}}
\caption{Cambrian meet-congruences on $\Weak^{(2)}(W)$ and $\Weak^{(3)}(W)$ for $W$ of type $A_2$}
\label{mCamb 23}
\end{figure}
\begin{figure}
\scalebox{0.41}{\includegraphics{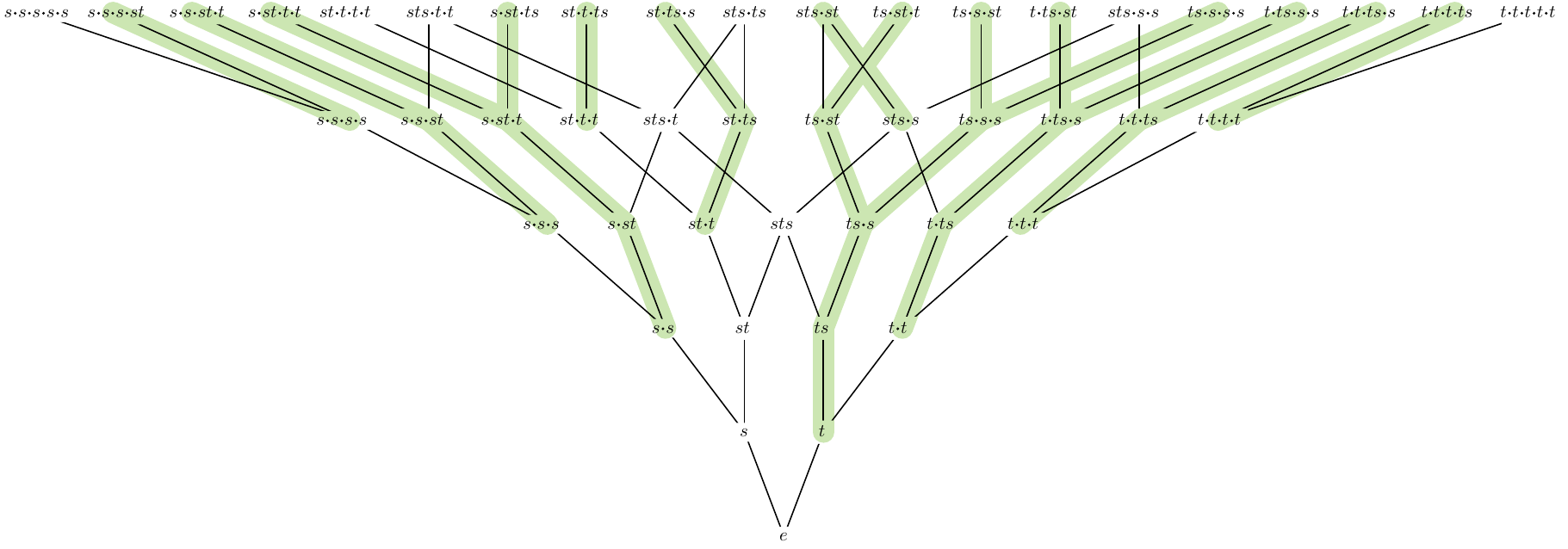}}
\caption{A Cambrian meet-congruence on $\Winf(W)$ for $W$ of type $A_2$}
\label{mCamb inf}
\end{figure}
\begin{figure}
\scalebox{0.67}{\includegraphics{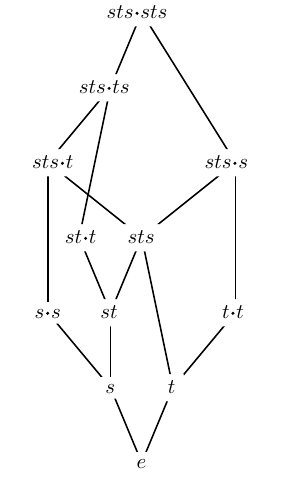}}\scalebox{0.67}{\includegraphics{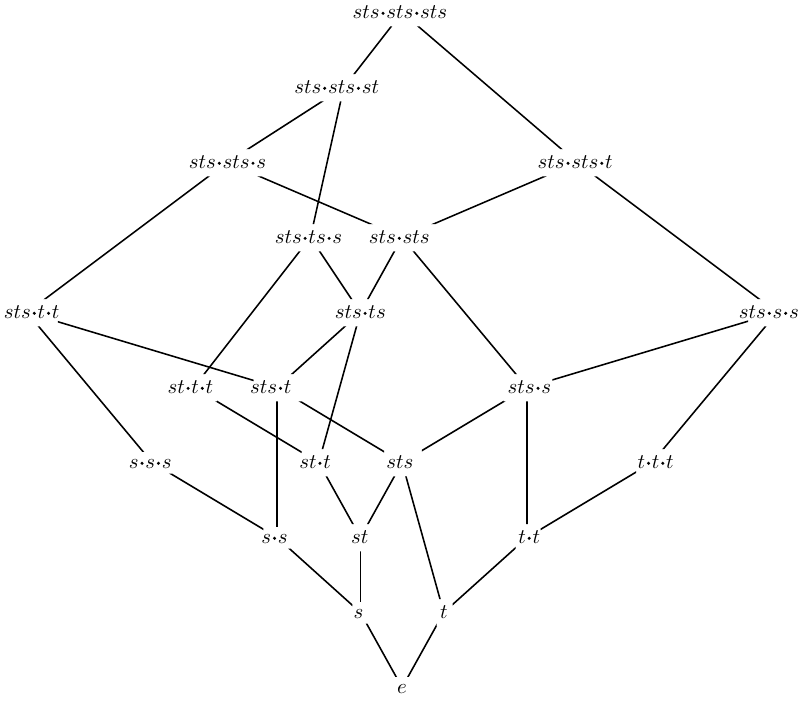}}
\caption{$m$-eralized $c$-Cambrian lattices for $W$ of type $A_2$, ${c=st}$, and $m\in\set{2,3}$}
\label{mCamb quo 23}
\end{figure}

\begin{example}\label{mCamb ex}
Figure~\ref{mCamb 23} illustrates the meet-congruences $\Thcm$ on $\Wm(W)$ for $W$ of type $A_2$, $c=st$, and $m\in\set{2,3}$.
Figure~\ref{mCamb inf} illustrates the meet-congruence $\Thcm$ on $\Winf(W)$ for $W$ of type $A_2$, $c=st$, and $m = \infty$.
Figure~\ref{mCamb quo 23} illustrates the meet-quotients corresponding to the meet-congruences $\Thcm$ on $\Wm(W)$ for $W$ of type $A_2$, $c=st$, and $m\in\set{2,3}$. In other words, Figure~\ref{mCamb quo 23} illustrates $m$-eralized $c$-Cambrian lattices for $W$ of type $A_2$, ${c=st}$, and $m\in\set{2,3}$.
\end{example}

When $W$ is finite, the $c$-Cambrian meet-congruence $\Theta_c^{(1)}$ on $\Weak^{(1)}(W)=W$ coincides, as an equivalence relation, with the $c$-Cambrian lattice congruence on~$W$.
The $c$-Cambrian lattice congruence on $W$ has a simple characterization as a join (in the lattice of lattice congruences on $W$) of join-irreducible lattice congruences.
Here, we will not go into details on the lattice of lattice congruences on $W$, but the following statement is a version of the characterization:
The Cambrian lattice congruence on~$W$ is the smallest lattice congruence on $W$ that contracts all edges $(ts)^{\frac{k-1}2}\covered(ts)^{\frac k2}$ such that $s$ is before $t$ in a reduced word for $c$ and $2\le k<\m(s,t)$.

We might similarly want to describe~$\Thcm$ as the smallest meet-congruence on $\Wm(W)$ contracting some (preferably small) set of edges.
(Equivalently, in light of Theorem~\ref{ji mc thm}, we might describe~$\Thcm$ as a join of join-irreducible meet-congruences.)
We have not succeeded in identifying a suitable set of edges, and it appears from examples that such a set of edges must be quite large.
On the other hand, Theorem~\ref{mi mc thm} makes it possible to describe~$\Thcm$ as the meet of meet-irreducible meet-congruences.
The case $m=1$ of the following theorem is \cite[Theorem~4.1.2]{meetcong}.

\begin{theorem}\label{mCamb char}
Let $W$ be a finite Coxeter group, fix a Coxeter element $c$, and take $0\le m\le\infty$.
\begin{enumerate}[label=\bf\alph*., ref=\alph*]
\item\label{mCamb meet of mi}
The set $\sett{\MIconm(x):x\in\JIrr(\Wm(W))\cap\Cambm(W,c)}$ is the unique minimal set of completely meet-irreducible meet-congruences on $\Wm(W)$ whose meet is~$\Thcm$.  
\item\label{mCamb largest}
The meet-congruence $\Thcm$ is the largest meet-congruence not contracting any edges $j_*\covered j$ such that $j$ is a join-irreducible $c$-sortable element of $\Wm(W)$.
\item\label{mCamb contra}
The set $\nonedges(\Thcm)$ is the smallest set of edges of $\Wm(W)$ that is closed under meet-contraforcing in polygons and contains all edges $j_*\covered j$ such that $j$ is a join-irreducible $c$-sortable element of $\Wm(W)$.
\end{enumerate}
\end{theorem}

Our proof of Theorem~\ref{mCamb char} relies on the following characterization of the join-irreducible elements of $m$-Cambrian lattices.  
(We will outline a more direct, but partly conjectural, proof below.)

\begin{theorem}\label{sort ji char}
Let $W$ be a finite Coxeter group, fix a Coxeter element $c$, and take $0\le m\le\infty$.
\begin{enumerate}[label=\bf\alph*., ref=\alph*]
\item \label{ji either way}
A $c$-sortable element of $\Wm(W)$ is join-irreducible as an element of $\Cambm(W,c)$ iff it is join-irreducible as an element of $\Wm(W)$.
\item \label{the jis are}
An element of $\Wm(W)$ is $c$-sortable and join-irreducible if and only if its Garside factorization is $\x_1\cdots\x_k$ (necessarily with $k\le m$) such that $x_1$ is a $c$-sortable join-irreducible element of $W$, $s$ is the unique right descent of $x_1$, and $x_i=s$ for $i=2,\ldots,k$.
\end{enumerate}
\end{theorem}

\begin{figure}
\scalebox{0.67}{\includegraphics{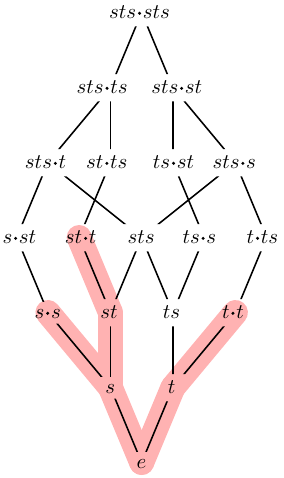}}\scalebox{0.67}{\includegraphics{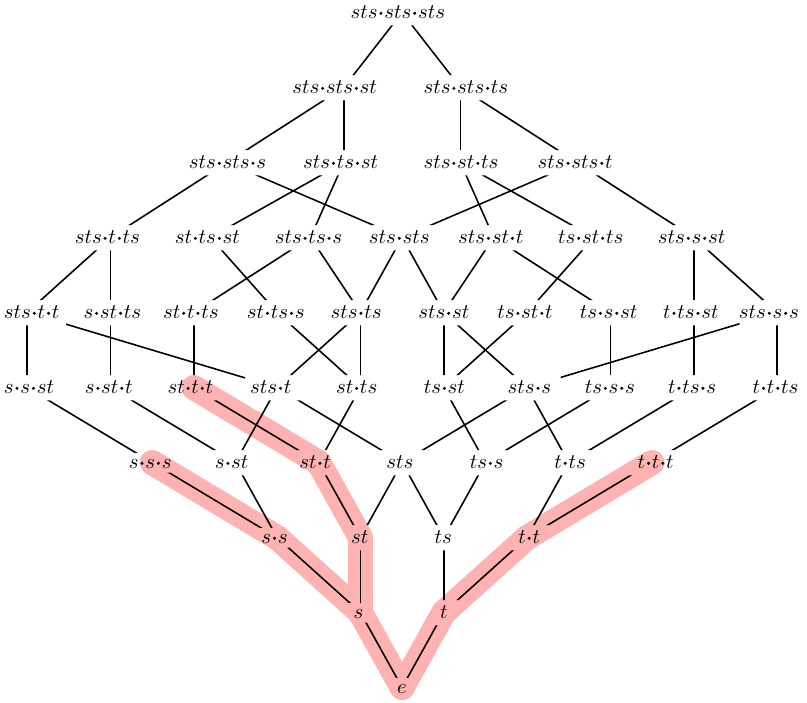}}
\caption{The smallest set of non-edges that determines $\Cambm(W,c)$ for $c=st$ and $W$ of type $A_2$, $m\in\set{2,3}$}
\label{mCamb ji fig}
\end{figure}

\begin{example}\label{mCamb ji  ex}
Take $W$ of type $A_2$ and $c=st$.
Figure~\ref{mCamb ji fig} shows $\Wm(W)$ for $m\in\set{2,3}$ with the edges $j_*\covered j$ shaded for $c$-sortable join-irreducible elements~$j$.
Theorem~\ref{sort ji char}.\ref{ji either way} characterizes these elements~$j$.
Theorem~\ref{mCamb char}.\ref{mCamb largest} says that the $m$-eralized $c$-Cambrian meet-congruence is the largest congruence not contracting the highlighted edges.
Theorem~\ref{mCamb char}.\ref{mCamb contra} says that $\nonedges(\Thcm)$ is obtained from the highlighted edges by meet-contraforcing in polygons.
\end{example}

For emphasis, we restate Theorem~\ref{sort ji char} as an alternative definition of the $m$-eralized $c$-Cambrian lattice.

\begin{corollary}\label{mCamb alt def}
Let $W$ be a finite Coxeter group, fix a Coxeter element $c$, and take $0\le m\le\infty$.
Then $\Cambm(W,c)$ is the join-sublattice of $\Wm(W)$ generated by elements with Garside factorization is $\x_1\cdots\x_k$ such that $x_1$ is a $c$-sortable join-irreducible element of $W$, $s$ is the unique right descent of $x_1$, and $x_i=s$ for $i=2,\ldots,k$.
\end{corollary}

Surprisingly, the proof of Theorem~\ref{sort ji char}, and thus the proof of Theorem~\ref{mCamb char}, begins with an \emph{enumerative} result of Stump, Thomas, and Williams~\cite{Cataland}.
When $m<\infty$ and~$W$ is finite, the \newword{$m$-Fuss-Narayana numbers} $h_0(W,m),\ldots,h_n(W,m)$ constitute the $h$-vector of the $m$-cluster complex.
(See \cite[Section~10]{gcccc}, \cite[Section~5.2]{Armstrong}, and \cite[Chapter~5]{Cataland}.)
Results of~\cite{Cataland} show that the $i\th$ $m$-Fuss-Narayana number equals the number of $c$-sortable elements that cover exactly $i$ elements.
Specifically, there are three realizations of the $m$-eralized $c$-Cambrian lattice in \cite{Cataland}, all isomorphic by \cite[Theorem~5.7.3]{Cataland} and \cite[Theorem~6.8.6]{Cataland}.
Thus \cite[Corollary~5.6.3]{Cataland} says that $h_i(W,m)$ is the number of elements of $\Cambm(W,c)$ that are covered by exactly~$i$ elements.
But \cite[Theorem~4.5.2]{Cataland} says that the dual of $\Cambm(W,c)$ is isomorphic to an $m$-eralized Cambrian lattice for a possibly different Coxeter element, so $h_i(W,m)$ is also the number of elements of $\Cambm(W,c)$ that cover exactly~$i$ elements.
(In the $m=1$ case, that fact is \cite[Corollary~9.3]{sortable}.)
In particular, $h_1(W,m)$ is the number $c$-sortable elements that are join-irreducible as elements of $\Cambm(W,c)$.
This number is known to be $h_1(W,m)=\frac{nmh}2$, where~$n$ is $|S|$ and~$h$ is the Coxeter number of $W$.
(See \cite[Theorem~10.2]{gcccc} and \cite[Theorem~3.5.6]{Armstrong}.)
The number $\frac{nmh}2$ is also $m$ times the number of reflections in $W$, or in other words the number of colored reflections in the sense of \cite[Section~2.9.3]{Cataland} (reviewed later in Section~\ref{descent sec}).

\begin{proof}[Proof of Theorem~\ref{sort ji char}]
Every element of $\Winf(W)$ is contained in $\Weak^{(m)}$ for some $m$, so the proposition for $m=\infty$ follows from the proposition for $m<\infty$.
Thus we assume $m<\infty$.

The crux of the proof is to observe that each element $\x_1\cdots\x_k$ described in Assertion~\ref{the jis are} is $c$-sortable and is join-irreducible as an element of $\Wm(W)$.
To prove $c$-sortability, note that $\x_1$ is $c$-sortable and the $c$-sorting word for $\x_1$ must end with $\s$.  
Thus in particular, $\s$ has not been skipped before end of the $c$-sorting word for $\x_1$ and therefore additional copies of $\s$ can be appended to the end without destroying $c$-sortability.
To prove join-irreducibility, note that every word for $\x_1$ ends in~$\s$.
Thus, since $\x_2=\x_3=\cdots=\x_k=\s$ and no braid relation involves a word containing $\s\s$, every word for $\x_1\cdots\x_k$ ends in~$\s$, so $\x_1\cdots\x_k$ is join-irreducible as an element of $\Wm(W)$.

Since there are $\frac{nh}2$ $c$-sortable join-irreducible elements of $W$, it is apparent that there are $\frac{nmh}2$ elements of the form described in Assertion~\ref{the jis are}.
(To each $c$-sortable join-irreducible element of $W$, one appends anywhere from $0$ to $m-1$ copies of of its unique right descent.)
Since each of them is $c$-sortable and join-irreducible in $\Cambm(W,c)$, they are precisely the $\frac{nmh}2$ $c$\nobreakdash-sortable join-irreducible elements of $\Cambm(W,c)$.

We see that every $c$-sortable element that is join-irreducible as an element of $\Cambm(W,c)$ is also join-irreducible as an element of $\Wm(W)$.
(Recall from the discussion in the paragraph before Theorem~\ref{ji sets coincide} that this need not be the case for a general meet-congruence.)
Conversely, Theorem~\ref{mCamb mc} and Proposition~\ref{quot covers} combine to imply that every $c$-sortable element that is join-irreducible as an element of $\Wm(W)$ is also join-irreducible as an element of $\Cambm(W,c)$.
\end{proof}

\begin{proof}[Proof of Theorem~\ref{mCamb char}]
In light of Theorem~\ref{mCamb mc}.\ref{mCamb mc exists}, Theorem~\ref{sort ji char}.\ref{ji either way} is Condition~\ref{2 ji} of Theorem~\ref{ji sets coincide} for the meet-congruence $\Thcm$.
Thus, Theorem~\ref{ji sets coincide}  says that the set $\sett{\MIconm(x):x\in\JIrr(\Wm(W))\cap\Cambm(W,c)}$ is the unique minimal set of completely meet-irreducible meet-congruences whose meet is~$\Thcm$.  
We have established Assertion~\ref{mCamb meet of mi}.
Assertion~\ref{mCamb largest} is a restatement of Assertion~\ref{mCamb meet of mi}, and Assertion~\ref{mCamb contra} follows by Theorem~\ref{contra}.
\end{proof}

We state the following enumerative result for emphasis.

\begin{corollary}\label{mCamb count}
Let $W$ be a finite Coxeter group, fix a Coxeter element $c$, and take $0\le m<\infty$.
The unique minimal set of completely meet-irreducible meet-congruences on $\Wm(W)$ whose meet is~$\Thcm$ has cardinality $\frac{nmh}2$.
\end{corollary}

For a more direct proof of Theorem~\ref{mCamb char}, not using enumerative results, one might prove the following conjecture and obtain Theorem~\ref{sort ji char}.\ref{ji either way} as a corollary.
We would expect to prove Conjecture~\ref{mCamb covers} by the usual induction on length and rank, but some additional lemmas that hold for $c$-sortable elements in $W$ would need to be $m$-eralized.

\begin{conjecture}\label{mCamb covers} 
Let $W$ be a finite Coxeter group, fix a Coxeter element $c$, and take $0\le m\le\infty$.  
If $v\in\Cambm(W,c)$, then the map $\pidown^c$ restricts to a bijection from the set of elements covered by $v$ in $\Wm(W)$ to the set of elements covered by $v$ in $\Cambm(W,c)$.
\end{conjecture}

The case of Conjecture~\ref{mCamb covers} where $m=1$ and $W$ is finite is a special case of a fact that holds for all lattice congruences on finite lattices.
(See \cite[Proposition~9\nobreakdash-5.10]{regions9}.)

\section{The $m$-descent map and its meet-congruence}\label{descent sec}  
The starting point of this section is the following observation.

\begin{theorem}\label{pidown des}
Let $W$ be a finite Coxeter group, fix a Coxeter element $c$, and take $0\le m\le\infty$.
Let $\Theta$ be the meet-congruence $\Thcm\join\Thcinvm$ on $\Wm(W)$.
\begin{enumerate}[label=\bf\alph*., ref=\alph*]
\item \label{c cinv w0}
The join-sublattice $\pdt(\Wm(W))$ of $\Wm(W)$ is the set of all elements of the form $\w_0(J_1)\cdots\w_0(J_m)$ such that ${S\supseteq J_1\supseteq J_2\supseteq\cdots\supseteq J_m}$.
\item \label{c cinv ji}
The join-irreducible elements of $\pdt(\Wm(W))$ are the elements of the form $\s^k$ for $s\in S$ and $1\le k\le m$.
\end{enumerate}
\end{theorem}
\begin{proof}
Corollary~\ref{join pidown} says that $\pdt(\Wm(W))$ is the set of elements that are both $c$-sortable and $c^{-1}$-sortable.
We will show that an element $v$ is both $c$-sortable and $c^{-1}$-sortable if and only if it is of the form described in Assertion~\ref{c cinv w0}.  
The result for $m=1$ is known and can be found in the proof of \cite[Theorem~4.1.4]{meetcong}.  

In~\cite{Cataland}, factorwise $c$-sortable elements \cite[Definition~6.4.1]{Cataland} are defined and shown to be the same as $c$-sortable elements \cite[Corollary~6.4.4]{Cataland}.
We will not need the complete details of the definition.
An element $v$ is factorwise $c$-sortable if and only if its Garside factorization $\x_1\cdots\x_k$ has the property that each $x_i$ is a nontrivial $c_i$\nobreakdash-sortable element of parabolic subgroup $W_{J_{i-1}}$, where the~$c_i$ are defined recursively in terms of $x_{i-1}$ and $c_{i-1}$ and $J_i$ is the smallest standard parabolic subgroup containing $x_{i-1}$, with $J_0=S$ and $c_1=c$.
The $J_i$ satisfy ${S\supseteq J_1\supseteq J_2\supseteq\cdots\supseteq J_m}$.
Suppose an element $v$ is both factorwise $c$-sortable and factorwise $c^{-1}$-sortable.
Then in particular $x_1$ is $c_1$-sortable and $(c_1)^{-1}$-sortable, so $x_1=w_0(J_1)$ by the $m=1$ case.
At that point, it is immediate from the recursive definition of~$c_2$ that $x_2$ is both $c_2$-sortable and $(c_2)^{-1}$-sortable. 
Thus $x_2=w_0(J_2)$, and we can see that $x_3$ is both $c_3$-sortable and $(c_3)^{-1}$-sortable. 
Proceeding in this manner, we see that every element that is both $c$-sortable and $c^{-1}$-sortable (and therefore both factorwise $c$-sortable and factorwise $c^{-1}$-sortable) has the form described in Assertion~\ref{c cinv w0}.
It is also immediate from \cite[Definition~6.4.1]{Cataland} that every element of that form is both factorwise $c$-sortable and factorwise $c^{-1}$\nobreakdash-sortable, and thus both $c$-sortable and $c^{-1}$-sortable by \cite[Corollary~6.4.4]{Cataland}.
We have established Assertion~\ref{c cinv w0}.

It is immediate that every element of the form $\s^k$ for $s\in S$ and $1\le k\le m$ is join-irreducible in $\Wm(W)$ and thus in $\pdt(\Wm(W)$ by Proposition~\ref{quot covers}.
To see that these are the only join-irreducible elements of $\pdt(\Wm(W))$, consider an element $v=\w_0(J_1)\cdots\w_0(J_k)$ of the join-sublattice $\pdt(\Wm(W))$ with $|J_i|>1$ for some~$i\le k$.
Indeed, let $i$ be maximal such that $|J_i|>1$, so that $v=\w_0(J_1)\cdots\w_0(J_i)\cdot\s^{k-i}$ for some $s\in S$.
Conjugating in $W_{J_i}$, we see that $w_0(J_i)sw_0(J_i)$ is some element $t\in J\subseteq S$, so $v=\w_0(J_1)\cdots\w_0(J_{i-1})\cdot\t^{k-i}\cdot\w_0(J_i)$.
(This is no longer the Garside factorization.)
Since $|J_i|>1$, $w_0(J_i)$ has more than one right descent in $W$, so~$v$ has more than one right descent in $\Bp$.
This is Assertion~\ref{c cinv ji}.
\end{proof}

\begin{figure}  
\scalebox{0.72}{\includegraphics{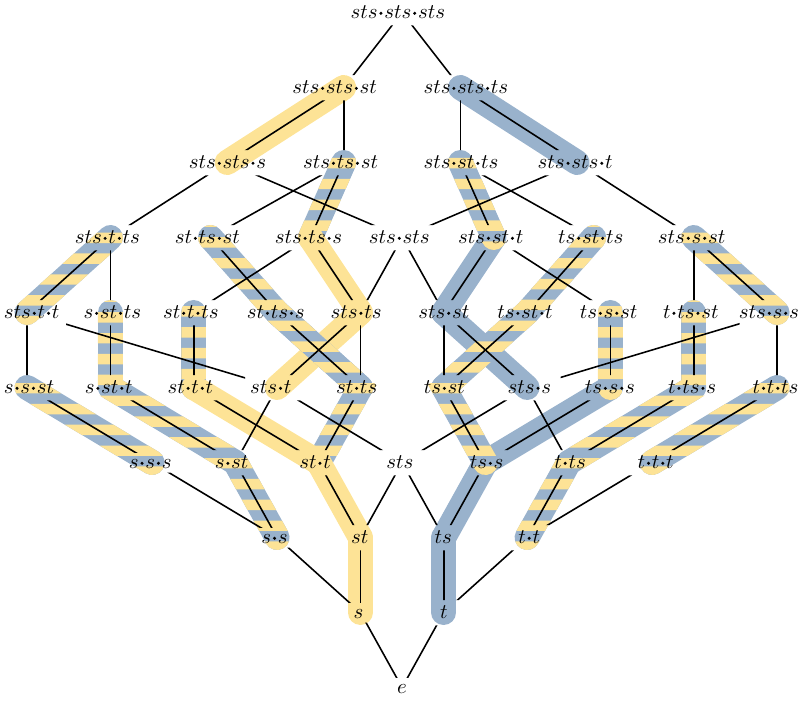}}
\caption{$\Thcm\join\Thcinvm$ on $\Weak^{(3)}(W)$ for $W$ of type $A_2$}
\label{snakes fig}
\end{figure}

\begin{example}\label{join of mCamb ex}
Figure~\ref{snakes fig} shows the meet-congruence $\Thcm\join\Thcinvm$ of $\Weak^{(3)}(W)$ for $W$ of type $A_2$ and $c=st$. 
Edges contracted by $\Thcm$ are shown in blue (or darker gray), edges contracted by $\Thcinvm$ are shown in yellow (or lighter gray), and edges contracted by both are shown striped.
\end{example}

Theorem~\ref{pidown des} in particular shows that the meet-congruence $\Thcm\join\Thcinvm$ is independent of the choice of Coxeter element~$c$.
We consider a generalization of this meet-congruence, removing the requirement that $W$ is finite:
Let $\Thdesm$ be the meet-congruence such that the set of all bottom elements of $\Thdesm$-classes is the partial join-sublattice generated by $\set{\s^k:s\in S,1\le k\le m}$.
We write $\pides m$ for the associated downward projection map.
The existence of $\Thdesm$ is guaranteed by Theorem~\ref{quot partial}.
Theorem~\ref{pidown des} says that $\Thdesm=\Thcm\join\Thcinvm$ when~$W$ is finite.

In the case $m=1$, the lattice congruence that is the join of the Cambrian lattice congruences $\Theta_c$ and $\Theta_{c^{-1}}$ consists of the fibers of the map sending an element to its left descent set.
Thus Theorem~\ref{pidown des} also leads us to define, for $0\le m\le\infty$, an $m$-eralization of the (left) descent set of an element of $W$.
Given $x\in\Wm(W)$ and $1\le i\le m$, define $D_i(x)=\set{s\in S:\s^i\le x}$.
Equivalently, $D_i(x)=\set{s\in S:\s^i\le\pides{m}(x)}$.
Define $\des^{(m)}_L(x)$ to be the sequence $(D_1(x),\ldots,D_m(x))$, understood to mean an infinite tuple $(D_1(x),D_2(x),\ldots)$ when $m=\infty$, and call $\des^{(m)}_L$ the \newword{$m$-(left) descent map}.

Let $\widetilde\D^{(m)}$ be the set of sequences $(D_1,\ldots,D_m)$ with ${S\supseteq D_1\supseteq D_2\supseteq\cdots\supseteq D_m}$, partially ordered by entrywise inclusion.
Again, $(D_1,\ldots,D_m)$ is understood to mean $(D_1,D_2,\ldots)$ when $m=\infty$.
This is a finitary distributive lattice isomorphic to the product of $|S|$ copies of the chain $0\covered1\covered\cdots\covered m$ (understood to be an infinite chain $0\covered1\covered\cdots$ when $m=\infty$).
The isomorphism sends $(D_1,\ldots,D_m)$ to the tuple $(k_s:s\in S)$ such that $k_s$ is the number of entries of $(D_1,\ldots,D_m)$ that contain $s$.

Let $\D^{(m)}$ be the downset of $\widetilde\D^{(m)}$ consisting of sequences $(D_1,\ldots,D_m)$ such that~$W_{D_i}$ is finite for all $1\le i\le m$.
Thus $\D^{(m)}$ is a finitary meet-semilattice.
It is a distributive lattice if and only if it is a lattice if and only if~$W$ is finite.

Define a map $\zeta:\D^{(m)}\to\pides{m}(\Wm(W))$ recursively as follows.
Let $\phi_{D_1}$ be the map on $\Wm(W)$ that conjugates each Garside factor by $w_0(D_1)$ and set 
\[\zeta(D_1,\ldots,D_m)=\w_0(D_1)\cdot\phi_{D_1}(\zeta(D_2,\ldots,D_m)),\] 
with $\zeta$ of the empty sequence understood to be $\e$.

\begin{theorem}\label{des}\
\begin{enumerate}[label=\bf\alph*., ref=\alph*]
\item \label{des hom}
$\des_L^{(m)}$ is a surjective meet-homomorphism from the $m$-weak order to $\D^{(m)}$.
\item \label{des cong}
$\Thdesm$ is the corresponding meet-congruence on $\Wm(W)$ (so that $\pides{m}$ is the projection to bottom elements of $\Thdesm$-classes).
\item \label{pides char}
$\pides{m}(\Wm(W))$ is the set of elements of the form $\w_0(J_1)\cdots\w_0(J_k)$ with ${S\supseteq J_1\supseteq J_2\supseteq\cdots\supseteq J_k}$ such that $W_{J_1}$ is finite and ${k\le m}$.
\item\label{des pidown}
The map $\zeta$ is an isomorphism from $\D^{(m)}$ to $\pides{m}(\Wm(W))$ and furthermore ${\zeta\circ\des_L^{(m)}=\pides{m}}$.
\item\label{des meet of mi}
$\sett{\MIconm(\s^k):s\in S,\,0<k\le m}$ is the unique minimal set of completely meet-irreducible meet-congruences on $\Wm(W)$ whose meet is~$\Thdesm$.  
\item \label{des largest}
$\Thdesm$ is the largest meet-congruence not contracting any edges $\s^k\covered\s^{k+1}$ such that $s\in S$ and $0\le k<m$.
\item \label{des contra}
$\nonedges(\Thdesm)$ is the smallest set of edges that contains all edges $\s^k\covered\s^{k+1}$ for all $s\in S$ and $0\le k<m$ and is closed under meet-contraforcing in polygons.
\end{enumerate}
\end{theorem}

\begin{example}\label{des ex}
The meet-congruence of $\Weak^{(3)}$ pictured in Figure~\ref{snakes fig} is $\Theta_\des^{(3)}$ and serves to illustrate Theorem~\ref{des}.
\end{example}

\begin{remark}\label{subtlety}
It is tempting to confuse the sequence $(D_1(x),\ldots,D_m(x))$ in the definition of $\des^{(m)}_L(x)$ with the sequence $J_1\supseteq J_2\supseteq\cdots\supseteq J_k$ appearing in Assertion~\ref{pides char} of Theorem~\ref{des}.
However, they are not usually the same.
For example, suppose $S=\set{s,t}$ and $\m(s,t)=3$ and take $x$ to be the element with Garside factorization $\s\t\s\cdot\s$.
Thus $x=\pides{m}(x)=\w_0(\set{s,t})\cdot\w_0(\set{s})$.
However, $\s\t\s\cdot\s=\s\join(\t\cdot\t)$, so $\des^{(m)}_L(x)$ is $(\set{s,t},\set{t})$, not $(\set{s,t},\set{s})$.
Correspondingly, because $w_0(\set{s,t})\cdot t\cdot w_0(\set{s,t})=sts\cdot t\cdot sts=s$, we see that $\zeta(\set{s,t},\set{t})=\w_0(\set{s,t})\cdot \s=\s\t\s\cdot\s$.
\end{remark}

\begin{remark}\label{might instead}
As an alternative to $\des^{(m)}_L$ as defined above, one might instead choose to define the ``$m$-(left) descent map''  as ``the sequence of left descent sets of the Garside factors of $x$''.
(That these two maps are not the same can be seen from the example in Remark~\ref{subtlety}.)
Extrapolating from the observation that ``lattice congruences usually get the combinatorics of the weak order right'' to meet-congruences of the $m$-weak order, we expect that the definition of $\des^{(m)}_L(x)$ given here will be the more natural choice.
\end{remark}

The case $m=1$ of Theorem~\ref{des} is \cite[Theorem~4.1.4]{meetcong}. 
To prove the general case, we need one more construction from~\cite[Section~2.9.3]{Cataland} to prove a necessary lemma.
Choose a word $a_1\cdots a_j$ for an element $x\in\Bp$, so that each $a_i$ is an element of~$S$.  
Write $\alpha_{a_i}$ for the simple root associated to $a_i$ and let $\beta_i$ be the positive root $\pm(a_1\cdots a_{i-1}\alpha_{a_i})$.  
Let $k_i$ be the number of times $\beta_i$ appears in the sequence $\beta_1,\ldots,\beta_{i-1}$.
The \newword{colored inversion sequence} of $a_1\cdots a_j$ is $\beta_1^{(k_1)},\ldots,\beta_j^{(k_j)}$.
The \newword{colored inversion set} $\inv(x)=\sett{\beta_1^{(k_1)},\ldots,\beta_j^{(k_j)}}$ depends only on the element~$x$, not on the choice of word $a_1\cdots a_j$ \cite[Lemma~2.9.2]{Cataland}.
If $x\le y$ in $\Wm(W)$, then $\inv(x)\subseteq\inv(y)$, but the converse fails \cite[Section~2.9.3]{Cataland}.

\begin{lemma}\label{sk join w0}
Suppose $k\ge1$ and $s\in J\subseteq S$ and define $t=w_0(J_i)sw_0(J_i)\in S$.
Then $\w_0(J)\join\s^k=\w_0(J)\cdot\t^{k-1}$.
\end{lemma}
\begin{proof}
We first note that $\s\w_0(J)=\w_0(J)\t$ in $\Bp$.
To see why, note that the left descent set of $w_0(J)$ is $J$, so $w_0(J)$ has a reduced word that begins with $s$ and ends with a reduced word for $sw_0(J)$.
Similarly, the right descent set of $w_0(J)$ is $J$, so $w_0(J)$ has a reduced word that begins with a reduced word for $w_0(J)t$ and ends with~$t$.
But also $sw_0(J)=w_0(J)t$.
Writing $x$ for $sw_0(J)=w_0(J)t$, we see that there are braid relations that turn the word $\s\w_0(J)$ into the concatenation $\s\x\t$ and then into $\w_0(J)\t$.

Now, $\w_0(J)\le\w_0(J)\cdot\t^{k-1}$, and since $\w_0(J)\cdot\t^{k-1}=\s^{k-1}\cdot\w_0(J)$ and $s\le w_0(J)$, also $\s^k\le\w_0(J)\cdot\t^{k-1}$.
The right descent set of $\s^{k-1}\cdot\w_0(J)$ is all of $J$, because the right descent set of $w_0(J)$ is all of $J$.
For any $r\in J$, write $x_r$ for $w_0(J)\cdot r$.
Thus an element $y$ covered by $\w_0(J)\cdot\t^{k-1}$ starts with $\s^{k-1}$ and ends with $\x_r$ for some $r\in J$.
We verify that $y$ is not above both $\s^k$ and $\w_0(J)$.
If $r=t$, then the colored inversion of $\w_0(J)\cdot\t^{k-1}$ that is not a colored inversion of $y$ is $\alpha_s^{(k)}$, so that $y\not\ge\s^k$.
Otherwise, the colored inversion of $\w_0(J)\cdot\t^{k-1}$ that is not a colored inversion of $y$ is $u^{(1)}$ for some $u\in S$, so that $y\not\ge\w_0(J)$.
We have shown that $\w_0(J)\cdot\t^{k-1}$ is an upper bound for $\w_0(J)$ and $\s^k$ but that any element covered by $\w_0(J)\cdot\t^{k-1}$ fails to be an upper bound.
\end{proof}

\begin{proof}[Proof of Theorem~\ref{des}]
For Assertion~\ref{pides char}, we check that an element of $\Wm(W)$ is the join of elements of the form $\s^k$ for $s\in S$ and $1\le k\le m$ if and only if it is of the form $\w_0(J_1)\cdots\w_0(J_k)$ as in the statement of the proposition.

For one direction, suppose $x=\Join\set{\s_1^{k_1},\ldots,\s_\ell^{k_\ell}}$ exists and let $\x_1\cdots\x_k$ be the Garside factorization of~$x$.
We will show that $x$ is of the correct form.
We may as well take $s_1,\ldots,s_\ell$ to be distinct elements of~$S$, because if $s_i=s_j$ for some $i\neq j$ with $k_i\le k_j$, then we can delete $\s_i^{k_i}$ from the list without changing the join.
Let $J=\set{s_1,\ldots,s_\ell}$.  
Since $\s_i\le x$ for all $i$, we have $\w_0(J)=\Join\set{\s_1,\ldots,\s_\ell}\le x$.
Lemma~\ref{Michel downset} then implies that $\x_1\ge\w_0(J)$, but since $x$ is in $\Bp_J$, we see that $\x_1=\w_0(J)$.
Now since $\w_0(J)\le x$, Lemma~\ref{sk join w0} implies that $x=\w_0(J)\cdot x'$, where $x'=\Join\set{\t_1^{j_1},\ldots,\t_m^{j_m}}$ with $m\le\ell$ and $\max(j_1,\ldots,j_m)<\max(k_1,\ldots,k_\ell)$.
By induction on this max, we eventually write~$x$ in the desired form.  

Conversely, if $x$ is of the desired form, then an appropriate choice of ${s_1,\ldots,s_\ell\in S}$ and $k_1,\ldots,k_\ell>0$ yields $x=\Join\set{\s_1^{k_1},\ldots,\s_\ell^{k_\ell}}$.
We have shown that the partial join-sublattice of $\Wm(W)$ generated by $\set{\s^k:s\in S,1\le k\le m}$ is the set of elements described in Assertion~\ref{pides char}, thus proving that assertion.

The above considerations also prove Assertion~\ref{des pidown}.
Thus in light of Assertion~\ref{pides char}, Theorem~\ref{quot pidown} says that $\pides m$ is a surjective meet-homomorphism from $\Wm(W)$ to the subposet induced by the elements of the form $\w_0(J_1)\cdots\w_0(J_k)$ such that ${S\supseteq J_1\supseteq J_2\supseteq\cdots\supseteq J_k}$ and such that $W_{J_1}$ is finite and ${k\le m}$.
By Assertion~\ref{des pidown}, $\des_L^{(m)}$ is the surjective meet-homomorphism $\zeta^{-1}\circ\pides m$.
This is Assertion~\ref{des hom}, and Assertion~\ref{des cong} follows by the definitions of $\Thdesm$ and~$\pides m$.

Finally, each element $\s^k$ is join-irreducible as an element of $\Wm(W)$ and thus as an element of the partial join-sublattice $\pides{m}(\Wm(W))$.
Since $\Thdesm$ was defined so that $\pides{m}(\Wm(W))$ is the partial join-sublattice generated by the elements $\s^k$, there are no other join-irreducible elements.
Theorem~\ref{mi mc thm}.\ref{minimal meet of mi} thus implies Assertion~\ref{des meet of mi}.
Assertion~\ref{des contra} follows by Theorems~\ref{mWeak lat} and~\ref{contra}.
\end{proof}

\end{document}